\documentclass[11pt,a4paper]{article}
\usepackage[margin=1.03in]{geometry}
\IfFileExists{libertinus.sty}{\usepackage[T1]{fontenc}\usepackage{libertinus}}{\usepackage[OT1]{fontenc}}
\usepackage{amsmath,amssymb,amsthm,mathtools,microtype}
\usepackage{xcolor}
\usepackage[colorlinks=true,linkcolor=blue!45!black,citecolor=blue!45!black,urlcolor=blue!45!black]{hyperref}
\hypersetup{pdftitle={A quantitative reverse Harge inequality and applications in convex geometry},pdfsubject={Gaussian comparison, centroid bodies, metric entropy and random sections}}
\allowdisplaybreaks[1]
\newcommand{\arxivref}[1]{\href{https://arxiv.org/abs/#1}{arXiv\kern.1em #1}}
\hypersetup{bookmarksnumbered=true}
\newtheorem{theorem}{Theorem}[section]
\newtheorem{lemma}[theorem]{Lemma}

\newtheorem{corollary}[theorem]{Corollary}
\theoremstyle{remark}\newtheorem{remark}[theorem]{Remark}
\newcommand{\E}{\mathbb E}\newcommand{\Pp}{\mathbb P}\newcommand{\R}{\mathbb R}\newcommand{\Cov}{\operatorname{Cov}}\newcommand{\Lip}{\operatorname{Lip}}\newcommand{\diam}{\operatorname{diam}}\newcommand{\tr}{\operatorname{tr}}\newcommand{\op}{\mathrm{op}}\newcommand{\HS}{\mathrm{HS}}\newcommand{\vr}{\operatorname{vr}}\newcommand{\B}{B_2^n}\newcommand{\id}{\operatorname{Id}}\newcommand{\e}{\mathrm e}

\DeclareMathOperator{\Var}{Var}
\DeclareMathOperator{\rank}{rank}
\DeclareMathOperator{\conv}{conv}
\title{A quantitative reverse Harg\'e inequality\\and applications in convex geometry}
\author{Silouanos Brazitikos\thanks{
Department of Mathematics and Applied Mathematics,
University of Crete, Heraklion, Greece.
Email: \texttt{silouanb@uoc.gr}.}}
\begin{document}
\maketitle

\begin{abstract}
Let $S_m$ be the normalized sum of $m$ independent
isotropic log-concave random vectors in $\R^n$.
For every $0\le\delta<1$ we construct a coupling of
$S_m$ with a random vector $Z$ such that
\[
 \sqrt{1-\delta}\,G
 \preceq_{\rm cx} Z
 \preceq_{\rm cx}\sqrt{1+\delta}\,G,
 \qquad
 \E[(S_m-Z)\otimes(S_m-Z)]
 \preceq\frac{C}{m}\e^{-cm\delta^2}I.
\]
The bound is optimal up to constants in the exponent.
The comparison extends to conditional log-concave
laws with dominated covariance matrices.

The above comparison has many applications. First, we obtain a unified approach to
covering numbers and mean projection volumes in
classical affine positions, sharp estimates for the
mean norms and covering numbers of centroid bodies
and their polars, and the optimal low-$M^*$ estimate
for independent log-concave rows.
The matrix form of the coupling also provides
simultaneous Gaussian approximation estimates
for matrix means and all their linear compressions.
We further establish sharp log-Sobolev bounds on convex
sets of large measure, with applications to the
uniform approximation of empirical second moments
of Lipschitz functions.

A second construction produces a log-concave
minorant in convex order with uniformly bounded
Fisher information matrix. We deduce dimension-free
bounds for the information capacity of isotropic
convex bodies and corresponding vector balancing
estimates, sharp comparisons between inner and outer
symmetrizations, and the reverse Faber--Krahn estimate
$\lambda_1(K\cap E)\le C\dim E$ for every central
section of an isotropic convex body.
\end{abstract}

\section{Introduction}
Let $G$ be a standard Gaussian vector in $\R^n$ and let $X$ be a
centered random vector with density $e^{-V}$, with
$\nabla^2 V\ge I$. Harg\'e's inequality \cite{Harge} states that
\[
 \E F(X)\le\E F(G)
\]
for every convex function $F$.
For norms instead of convex functions, a comparison
in the same direction was obtained by Eldan and Lehec
\cite[Theorem~1]{EL}. Using stochastic localization and a
stopping argument, they proved that if $X$ is isotropic then
\[
 \E\|X\|\le C\tau_n\sqrt{\log n}\,\E\|G\|
\]
for every norm on $\R^n$, where $\tau_n$ is the third-moment
parameter
\[
 \tau_n=\sup_X\sup_{\theta\in S^{n-1}}
 \left\|\E\big[\langle X,\theta\rangle X\otimes X\big]
 \right\|_{\HS},
\]
and the first supremum runs over all isotropic log-concave
random vectors in $\R^n$. Their approach also provides
an alternative proof of Harg\'e's inequality
\cite[Propositions~3 and~9]{EL}.

The companion inequality was recently established by
Bizeul and Klartag in \cite[Theorem~3.5]{BK}. They showed that
\[
 \E\|G\|\le C\tau_n\sqrt{\log n}\,\E\|X\|
\]
(see also Paouris and Pathak \cite{PP} for related
localized comparisons and their geometric applications).
Both inequalities hold more generally for gauges.
In view of the dimension-free bound on $\tau_n$
\cite{Letwin}, the resulting two-sided comparison
\[
 \frac{c}{\sqrt{\log n}}\,\E\|G\|
 \le\E\|X\|
 \le C\sqrt{\log n}\,\E\|G\|
\]
is optimal, up to numerical constants.
Our first question is whether there is a general reverse of Harg\'e's inequality for general convex functions. To be more precise, if $X$ is an isotropic log-concave vector in $\R^n$, is
there a constant $a>0$ such that
\[
 \E F(aG)\le \E F(X)
\]
for every convex function $F$? In general the answer is no. Suppose
that $X$ is supported on a bounded convex body $K$, and let
$F(x)=d(x,K)$ be the distance from $x$ to $K$. Then $F$ is convex and
$\E F(X)=0$, while $\E F(aG)>0$ for every $a>0$, because $aG$ lies
outside $K$ with positive probability. We therefore ask for an inequality of the form
\[
 \E F(aG)\le \E F(X)+\varepsilon
\]
for every convex $1$-Lipschitz function $F$. Using the central limit
theorem we expect that the inequality is true if  $\varepsilon$ is small enough when $X$ is replaced by the normalised sum of its independent copies, i.e. by $S_N=N^{-1/2}(X_1+\cdots+X_N)$. Therefore,  our question is how small $\varepsilon$ can be in terms
of $n$ and $N$.

For general Lipschitz functions
there is a useful benchmark. If the summands are independent
copies of an isotropic law with Poincar\'e constant $T$,
the Stein kernel estimate of Courtade, Fathi and Pananjady
\cite[Theorem~4.1]{CFP} gives
\[
W_2^2(S_m,G)\le\frac{n(T-1)}m,\qquad
 |\E F(S_m)-\E F(G)|\le\Lip(F)\sqrt{\frac{n(T-1)}m}.
\]
Here $W_2$ is the quadratic Wasserstein distance. The second
bound follows by Cauchy--Schwarz in an optimal coupling.
Under log-concavity the dimension-free Poincar\'e theorem of
Bizeul, Klartag and Lehec \cite{KLS} gives the bound
$W_2^2(S_m,G)\le Cn/m$. We will see that a change of size $\delta$
in the Gaussian covariance permits an exponential improvement
in the approximation by convex order. We also want the same
coupling to control the errors of all linear observations.

\subsection{The main comparison}
We say that a vector is isotropic if it is centred with covariance 
$I$. We will write $U\preceq_{\rm cx}V$ if $\E F(U)\le\E F(V)$ for
every convex test for which the expectations are defined.
For $x,y\in\R^n$, $x\otimes y$ is the operator
$z\mapsto\langle y,z\rangle x$. We use $\preceq$ for the
matrix comparison. For a linear subspace $E$, $P_E$ denotes the orthogonal
projection onto $E$ and $G_{n,k}$ is the standard Grassmannian. Finally, we will write $G_\Sigma=\Sigma^{1/2}G$,
also when $\Sigma$ is singular.

Convex-order comparisons have recently been
obtained under assumptions on the Laplace transforms.
In \cite{VanHandel}, Van Handel proved that every centered
$1$-subgaussian vector is dominated in convex order by
$CG$; see also the short
proof of Song and Talagrand \cite{SongTalagrand}.

Our aim is different. We seek for a two-sided comparison
with gaussian covariances arbitrarily close to that
of the original sum. Moreover, we require a single
coupling simultaneously
in every direction. Our main Theorem is the following.
\begin{theorem}\label{thm:two-sided}
Let $(\Theta_1,X_1),\dots,(\Theta_m,X_m)$ be independent pairs, where
each $X_i$ is a random vector in $\R^n$ and, conditionally on
$\Theta_i$, the law of $X_i$ is almost surely log-concave with mean
zero. Set
\[
 S_m=\frac1{\sqrt m}\sum_{i=1}^m X_i,\qquad
 \Sigma=\frac1m\sum_{i=1}^m\E\Cov(X_i\mid\Theta_i).
\]
Assume that there exists $\Lambda\ge1$, such that 
$\Cov(X_i\mid\Theta_i)\preceq\Lambda\Sigma$ almost surely
for every $i$. Then, for every $0\le\delta<1$ there is a coupling
$(S_m,Z_{m,\delta})$ such that
\begin{equation}\label{eq:sandwich}
 \sqrt{1-\delta}\,G_\Sigma\preceq_{\rm cx} Z_{m,\delta}
 \preceq_{\rm cx}\sqrt{1+\delta}\,G_\Sigma
\end{equation}
and
\begin{equation}\label{eq:matrix-coupling}
 \E[(S_m-Z_{m,\delta})\otimes(S_m-Z_{m,\delta})]
 \preceq \frac{C_\Lambda}{m}\e^{-c_\Lambda m\delta^2}\Sigma .
\end{equation}
In particular,
\begin{equation}\label{eq:conditional-sandwich}
 \E|S_m-Z_{m,\delta}|^2
 \le C_\Lambda\frac{\tr\Sigma}{m}\e^{-c_\Lambda m\delta^2}.
\end{equation}
The constants depend only on $\Lambda$.
\end{theorem}
\noindent \begin{remark}\label{rem:quadratic}
By \eqref{eq:matrix-coupling}, for every deterministic
linear map $T$,
\begin{equation}\label{eq:all-linear}
 \E|T(S_m-Z_{m,\delta})|^2
 \le\frac{C_\Lambda}{m}\e^{-c_\Lambda m\delta^2}
       \tr(T\Sigma T^{\mathsf T}).
\end{equation}
In particular, in the isotropic case, taking $\delta=0$
gives $Z_{m,0}\stackrel d=G$ and hence a \textit{single} coupling $(S_m,G)$
such that
\[
 \E|P_E(S_m-G)|^2\le C\frac{k}{m},
\]
for every $E\in G_{n,k}$.
Moreover, if $F$ satisfies
$|F(x)-F(y)|\le|T(x-y)|$, then the same bound as in
\eqref{eq:all-linear} holds for
$\E|F(S_m)-F(Z_{m,\delta})|^2$, without any convexity
assumption on $F$.
\end{remark}
\paragraph{Sketch of the proof.}
The proof consists of five steps.

\begin{itemize}

\item \emph{Gaussian resampling.}
For $X\sim\mu$, consider $Y=X+\sqrt hG$
and the conditional averaging operator
$T_hf(y)=\E[f(X)\mid Y=y]$.
The operator $P=T_h^*T_h$ is precisely the proximal
sampler studied in \cite{LST,CCSW}.
We use the contraction estimate (cf.\ \cite{KO})
\[
 \|P\|_{L_2^0(\mu)\to L_2^0(\mu)}
 \le\frac{T}{T+h},
 \qquad T=C_P(\mu),
\]
together with the pointwise covariance estimate
provided by Brascamp--Lieb \cite{BL}.

\item \emph{Covariance decomposition.}
We repeatdetly apply $P$ to represent $S_m$ as a sum of martingale differences $Y_t$, up to a vanishing
$L_2$ error.
Their conditional covariance matrices $B_t$ satisfy
\[
 \sum_t\E B_t\longrightarrow\Sigma,
 \qquad
 \sum_t\E|Y_t|^3\longrightarrow0.
\]
If $\sum_t B_t$ were deterministic, Gaussian replacement
would yield the Gaussian limit directly
(cf.\ \cite{Chatterjee,BelloniOliveira}).
The difficulty is that this sum is random.

\item \emph{Concentration of the covariance.}
We establish a trace exponential estimate for
$\sum_t(B_t-\E B_t)$, using the decay of covariance
under successive applications of $P$.

\item \emph{Stopping and correction.}
We modify the increments by stopping in directions
where the accumulated covariance is too large and
reserving the final steps for compensating the
remaining covariance error.
The aim is to construct increments $Y'_t$ with
conditional covariances $B'_t$ and predictable
matrices $R_t\succeq0$ such that
\[
 (1-\delta)R_t\preceq B'_t\preceq(1+\delta)R_t,
 \qquad
 \sum_tR_t=\sum_t\E B_t.
\]
Then theorem follows from Gaussian
replacement.
The corrected covariances are chosen by minimizing
a quadratic transportation cost, whose first variation
allows us to control the cost of the correction.

\item \emph{A single coupling for all directions.}
The preceding construction yields the estimate
\[
 \E|S_m-Z_{m,\delta}|^2
 \le\frac{C_\Lambda}{m}
       \e^{-c_\Lambda m\delta^2}\tr\Sigma.
\]
Using a separation argument we obtain a single
coupling satisfying the matrix inequality
\eqref{eq:matrix-coupling}.

\end{itemize}

\subsection{Consequences at different Gaussian scales}
Let $X$ be a centred log-concave vector. Unless otherwise specified, $X_i$  denote independent
copies of $X$. For a convex
body $K$ write $X_K$ for a uniform point of $K$. Moreover, as usual we write 
\[
 h_K(x)=\sup_{y\in K}\langle x,y\rangle,\qquad
 w(K)=\E h_K(G),\qquad
 M^*(K)=\int_{S^{n-1}} h_K\,d\sigma
\]
for the support function, the mean-width and mean of the support function over the sphere. 
Here $\sigma$ is normalized spherical measure, so
$w(K)=(\E|G|)M^*(K)$. If $0\in\operatorname{int}K$ we put
$M(K)=M^*(K^\circ)$. We write $N(A,B)$ for the least number
of translates of $B$ covering $A$, and $\vr(A)=(|A|/|B_2^d|)^{1/d}$
for the volume radius. A body is called isotropic if it has $\E X_K=0$ and $\Cov(X_K)=I$,
except where we specify a different volume normalization.

\begin{corollary}\label{thm:main}
Let $X_1,\ldots,X_m$ be independent isotropic log-concave
vectors. There exist numerical constants $C,c>0$ such that
for every convex $L$-Lipschitz function $F:\R^n\to\R$ we have
\begin{align}
 \E F(S_m)&\le \E F(\sqrt vG)+CL\sqrt{n/m}\,\e^{-cmv},&& v\ge C,\label{eq:upper-param}\\
 \E F(aG)&\le \E F(S_m)+CLa^2\sqrt{n/m}\,\e^{-cm/a^2},&&0<a\le c.\label{eq:lower-param}
\end{align}
More precisely, for every $v\ge1$ and $0<a\le1$,
there exist couplings $(S_m,\widehat S_m)$ and
$(S_m,\widetilde S_m)$ such that
\begin{equation}\label{eq:upperorder}
 \widehat S_m\preceq_{\rm cx}\sqrt vG,\ \ \
 \E[(S_m-\widehat S_m)\otimes(S_m-\widehat S_m)]
 \preceq
 \frac Cm\e^{-cm(v-1)^2/v}I,
\end{equation}
and
\begin{equation}\label{eq:lowerorder}
 aG\preceq_{\rm cx}\widetilde S_m, \ \ \
 \E[(S_m-\widetilde S_m)\otimes(S_m-\widetilde S_m)]
 \preceq
 \frac{Ca^4}{m}\e^{-cm(1-a^2)^2/a^2}I.
\end{equation}
In particular
\begin{align}
 \E F(cG)&\le \E F(S_m)+CL\sqrt{n/m}\,\e^{-cm},\label{eq:reverse}\\
 \E F(S_m)&\le \E F\left(C\sqrt{1+\frac{\log(\e n/k)}{m}}\,G\right)+CL\sqrt{\frac{k}{m}},\qquad 1\le k\le n.\label{eq:upper}
\end{align}
If $F$ is sublinear, then, for every fixed $\eta>0$,
\begin{equation}\label{eq:localized}
 \E F(G)\le C_\eta\sqrt{1+\frac{\log(\e n/k)}{m}}\,\E F(S_m)+\eta L\sqrt{k}.
\end{equation}
In particular, for every convex body $K$,
\begin{equation}\label{eq:double}
 \frac{c\,w(K)}{\sqrt{1+\log(\e n)/m}}
 \le\E h_K(S_m)\le C\sqrt{1+\frac{\log(\e n)}m}\,w(K).
\end{equation}
We note that all the upper bounds holds also for independent centered
log-concave summands with covariance matrices bounded above
by $I$.
\end{corollary}
\begin{remark}[Quantitative Strassen comparison]\label{thm:strassen}
Let $Z=Z_{m,\delta}$ and let $U,V$ have the laws of
$\sqrt{1-\delta}\,G_\Sigma$ and $\sqrt{1+\delta}\,G_\Sigma$.
By Strassen's theorem \cite{Strassen} the two convex orders
give couplings with $\E[Z\mid U]=U$ and $\E[V\mid Z]=Z$.
Given $Z$, draw $U,V$ from these conditional laws independently
of $S_m$ and of each other. Then
\[
 S_m-\E[V\mid S_m]=\E[S_m-Z\mid S_m],\qquad
 U-\E[S_m\mid U]=\E[Z-S_m\mid U].
\]
Conditional Jensen in every direction shows that the second
moment matrix of each expression is bounded by the right-hand
side of \eqref{eq:matrix-coupling}.
\end{remark}

\subsection{Geometric and probabilistic applications}

We describe the questions addressed in the rest of the paper.
The first five applications use a geometric average of
independent copies. It produces a law with a regular density
below the original law in convex order. The covering and random
section estimates use the comparison of sums. A Gaussian
observation connects the two arguments.

\paragraph{1. A regular convex-order minorant.}
The uniform measure on a convex body has infinite Fisher
information. Can we find a more regular probability measure
which is smaller in convex order and is still supported
inside the same body?

Theorem~\ref{thm:fisher} answers this question affirmatively
for every isotropic log-concave vector $X$. More precisely,
writing $T=C_P(X)$, we construct a log-concave vector $Z$
such that
\[
 Z\preceq_{\rm cx}X,\qquad
 \Cov(Z)\asymp T^{-1}I,\qquad
 \mathcal I(Z)\preceq CTI.
\]
In fact, the construction allows us to get arbitrarily close
to equality in the Cram\'er--Rao inequality: for every
$0<\varepsilon\le1$, we may choose $Z$ so that
\[
 (\Cov Z)^{-1}
 \preceq\mathcal I(Z)
 \preceq(1+\varepsilon)(\Cov Z)^{-1},
 \qquad
 \Cov(Z)\succeq\frac{c\varepsilon}{T}I.
\]

\paragraph{2. Information capacity.}
How small can the Fisher information matrix of a probability
density supported inside a given convex body be?
Motivated by the problem of keeping random walks inside
convex bodies, Smirnov and Vershynin \cite[Section~1.4]{SV}
introduced the information capacity
\[
 I(K)=\inf_p\|\mathcal I(p)\|_{\rm op}^{1/2},
\]
where the infimum is taken over smooth probability densities
supported in the interior of $K$.

As an application of Theorem~\ref{thm:fisher}, we show that
\[
 I(K)\le C\E\|X\|_K
\]
for every isotropic log-concave vector $X$.
In particular, Theorem~\ref{thm:capacity} gives
\[
 c\le I(K)\le C
\]
for every isotropic convex body, without any symmetry
assumption. Thus the information capacity is of constant
order in isotropic position.

\paragraph{3. Vector balancing and online discrepancy.}
Given a family of unit vectors, how small can we make their
sum by choosing appropriate signs? Banaszczyk's theorem
\cite{Banaszczyk} relates this problem to Gaussian measure.
More recent approaches use directional total variation
\cite{GFL} and Fisher information \cite{SV}.

Our estimate for the information capacity allows us to apply
both approaches to general symmetric convex bodies.
In particular, if $K$ is isotropic and
$v_1,\ldots,v_N\in B_2^n$, Theorem~\ref{thm:balancing}
shows that there exist signs $\varepsilon_j$ such that
\[
 \left\|\sum_{j=1}^N\varepsilon_jv_j\right\|_K\le C.
\]
For the isotropic cube, this recovers the dimension-free
Koml\'os bound of Guo--Fang--Lu \cite{GFL}.

If instead the signs are chosen independently at random,
we can keep all accepted partial sums inside $CtK$ by
discarding at most $CN/t$ steps in expectation.
Both results hold more generally for arbitrary symmetric
convex bodies, with the corresponding bounds expressed
in terms of $\E\|X\|_K$.

\paragraph{4. Projections and sections.}
How much can the volume of a projection or a central section
change when the inner regularization
$K_{\rm in}=K\cap(-K)$ is replaced by the outer regularization
$K_{\rm out}=\conv(K,-K)$?

This problem was studied by Vritsiou
\cite[Corollary~11]{Vritsiou} in connection with regular
$M$-ellipsoids for non-symmetric convex bodies.
For both projections and sections, Tziotziou
\cite[Theorems~1.1 and~1.2]{Tziotziou} subsequently obtained
a bound of order $(n/k)\log^3(\e n)$ for the ratio of
volume radii.

In Theorem~\ref{thm:innerouter} we remove the logarithmic
factor and obtain the optimal estimate
\[
 \max\left\{
 \left(\frac{|P_EK_{\rm out}|}{|P_EK_{\rm in}|}\right)^{1/k},
 \left(\frac{|K_{\rm out}\cap E|}{|K_{\rm in}\cap E|}\right)^{1/k}
 \right\}
 \le C\frac nk,
\]
whenever either $K$ or $K^\circ$ is centered.

The main ingredient is a more general estimate for
individual projections: for every isotropic log-concave
vector $X$ and every convex body $A$,
\[
 |P_EA|^{1/k}\le\frac Ck\E h_A(X).
\]
We prove this using the regular convex-order minorant of
Theorem~\ref{thm:fisher}. The remaining arguments rely
on the Rogers--Shephard and reverse Santal\'o inequalities.
As a consequence, we also recover Vritsiou's sharp
volume-product estimate \cite[Theorem~4]{Vritsiou}.
\paragraph{5. The reverse Faber--Krahn inequality.}
Let $\lambda_1(K)$ denote the first Dirichlet eigenvalue
of the Laplacian on a convex body $K$. The classical
Faber--Krahn inequality states that, among domains of
fixed volume, the Euclidean ball minimizes $\lambda_1$.
In particular,
\[
 \lambda_1(K)|K|^{2/n}\ge cn.
\]
There is no corresponding universal upper bound, since
a convex body may be arbitrarily thin in some direction.
Can we obtain a reverse inequality after a suitable
volume-preserving linear transformation?

This question goes back to Schmuckenschl\"ager
\cite{Schmuck} and was formulated as a conjecture by
Faifman and Polterovich \cite[Conjecture~5.1]{FP}.
An earlier estimate of order $n\log^2(\e n)$ is due to
Klartag and E.~Milman (see \cite[Proposition~4.8]{BK}).
Faifman and Polterovich \cite[Theorem~5.2]{FP} improved
this to $n\log(2+n)$. More recently, Colbrook and
Stepaniants \cite[Theorem~1.1]{CSspectral} established
the conjectured optimal bound
\[
 \inf_{T\in SL(n)}\lambda_1(TK)|K|^{2/n}\le Cn.
\]
For symmetric convex bodies, they also showed that
the bound holds in maximal Gaussian measure position.

Here we consider a stronger geometric question:
can we obtain an optimal estimate in isotropic position,
not only for the body itself but simultaneously for
all its central sections?

More generally, Theorem~\ref{thm:dirichlet} shows that
if $K$ supports a centered log-concave random vector
with covariance $\Sigma\succ0$, then
\[
 \lambda_1(K\cap E)
 \le C\tr(P_E\Sigma^{-1}),
 \qquad E\in G_{n,k}.
\]
In particular, for every isotropic convex body $K$,
without any symmetry assumption, we have
\[
 \lambda_1(K)\le Cn,\qquad
 \lambda_1(K\cap E)\le Ck
 \quad\text{for every }E\in G_{n,k}.
\]
The dependence on $k$ is optimal, as witnessed by
coordinate sections of the isotropic cube.

The main idea is to use the square root of the density
constructed in Theorem~\ref{thm:fisher} as a test
function in the Rayleigh quotient. The matrix bound
on its Dirichlet energy allows us to control the energy
in every subspace, and the Brunn--Minkowski inequality
for the first Dirichlet eigenvalue then gives the
estimate for the central sections.
\paragraph{6. Covering numbers, mean volumes of projections
and affine positions.}
Sudakov's inequality \cite{Sudakov} relates the Euclidean
covering numbers of a convex body to its Gaussian width.
A natural question is whether similar estimates can be
obtained using the mean of its support function with
respect to other probability measures.

This question is particularly relevant to the study of
affine positions of convex bodies. The recent work of
Bizeul--Klartag \cite{BK} and Bizeul \cite{BizeulMM}
gives the optimal estimates for the mean gauge and the
mean width in isotropic position. For a different geometric
approach involving centroid and Laplace bodies, we refer
to Brazitikos and Pandis \cite{BP}.
Furthermore, Paouris and Pathak
\cite[Theorems~1.1 and~1.3]{PP} established sharp bounds
for covering numbers and mean volumes of projections,
using Bobkov's maximal Gaussian measure position
\cite{Bobkov}.

Can one obtain these estimates from a single comparison
principle, rather than treating each position separately?

In Theorem~\ref{thm:entropy-general} we establish such
a principle. For every isotropic log-concave vector $X$
and every convex body $A$, put $J=\E h_A(X)$. Then
\[
 \log N(A,t\B)
 \le C\frac{J^2}{t^2}
       \log\left(\e+\frac{nt^2}{J^2}\right),
 \qquad t\ge\frac{J}{\sqrt n},
\]
and
\[
 W_{[k]}(A)\le CJ\sqrt{\frac{\log(\e n/k)}n},
 \qquad 1\le k\le n,
\]
where $W_{[k]}(A)$ denotes the normalized mean volume
of the $k$-dimensional projections of $A$.
The theorem also gives the corresponding estimates at
smaller scales and for non-isotropic auxiliary measures.

If $X=X_K$ is uniform on an isotropic convex body, we
may replace $J$ by the smaller quantity
\[
 \min\left\{
 \E h_A(X_K),\frac{nV(K[n-1],A)}{|K|}
 \right\}.
\]
More generally, our argument applies to Gaussian-weighted
measures on convex bodies. For an isotropic measure on $K$
with density proportional to $\e^{-\langle Qx,x\rangle/2}$
and $0\preceq Q\preceq(1-\eta)I$, we may take
\[
 J=\frac{\tr(I-Q)}{\eta^2}
\]
when $A=K$. The uniform and Gaussian-weighted cases are
thus treated by the same interpolation.

In particular, Corollary~\ref{cor:classical-positions}
shows that if $K$ is in isotropic or maximal Gaussian
measure position, with $|K|=|B_2^n|$, then
\[
 \max\big\{
 \log N(K,t\B),\log N(K^\circ,t\B),
 \log N(\B,tK),\log N(\B,tK^\circ)
 \big\}
 \le C\frac n{t^2}\log(1+t),
 \qquad t\ge1.
\]
We also obtain
\[
 \max\{W_{[k]}(K),W_{[k]}(K^\circ)\}
 \le C\sqrt{\log(\e n/k)}
\]
and, in particular,
\[
 M(K),M^*(K)\le C\sqrt{\log(\e n)}.
\]

The main point is that our Gaussian comparison controls
the mean widths of all local truncations of a convex body
in terms of the auxiliary parameter $J$.
The geometric arguments of Paouris--Pathak
\cite[Propositions~3.3 and~3.5]{PP} then yield the covering
and projection estimates. This provides a common proof
of the estimates in the two different positions.

\paragraph{7. Minimal mean width and minimal surface area.}
Two other natural positions are obtained by minimizing
the mean width or the surface area of a convex body
under volume-preserving linear transformations.

The problem of estimating the largest possible minimal
mean width was studied by Giannopoulos, Milman and
Rudelson \cite{GMR}. In the normalization
$|K|=|B_2^n|$, its optimal order is now known to be
$\sqrt{\log(\e n)}$; see \cite{BizeulMM,PP}.
However, a position which is optimal for one geometric
parameter need not be suitable for controlling covering
numbers. Indeed, Markessinis, Paouris and Saroglou
\cite{MPS} showed that neither the minimal mean width
position nor the minimal surface area position is
necessarily an $M$-position.

How far can these two positions be from an $M$-position?

We give a quantitative answer for symmetric convex
bodies. The worst-case orders of
\[
 \max\left\{
 \log N(K,\B),\log N(K^\circ,\B),
 \log N(\B,K),\log N(\B,K^\circ)
 \right\}
\]
are
\[
 n\log(\e+\log n)
 \qquad\text{and}\qquad
 n\log(\e n)
\]
in minimal mean width and minimal surface area position,
respectively, up to numerical constants in the covering
scale.

The upper bounds follow from the geometric parameters
associated with these positions, while the examples of
Markessinis--Paouris--Saroglou \cite{MPS} provide the
corresponding lower bounds. This illustrates the different
metric entropy behavior of the classical affine positions.

\paragraph{8. Centroid bodies and the subgaussian body.}
The geometry of $L_q$-centroid bodies is closely related
to the moment growth of linear functionals on log-concave
measures. Important estimates for their mean width were
obtained by Paouris \cite{Paouris} and E.~Milman
\cite{Milman}, while their covering numbers and mean norms
were studied by Giannopoulos, Stavrakakis, Tsolomitis and
Vritsiou \cite{GSTV}. Related questions concerning packing
numbers arise in the generalized dual Sudakov program
of Mendelson, Milman and Paouris \cite{MMP}, and in the
recent work of Hmadi and Liakopoulos \cite{HL}.

Our aim is to obtain sharp estimates which describe
simultaneously the dependence on the dimension, the
moment parameter $q$, and the covering scale.

In Theorem~\ref{thm:centroid-bodies} we prove that for
every isotropic log-concave vector $X$ and every
$1\le q\le n$,
\[
 \begin{split}
 M(Z_q(X))
 &\le C\left(\frac1{\sqrt q}
              +\sqrt{\frac{\log(\e n)}n}\right),\\
 M^*(Z_q(X))
 &\le C\left(\sqrt q
              +q\sqrt{\frac{\log(\e n)}n}\right).
 \end{split}
\]
Moreover, for either of the two bodies
\[
 D=Z_q(X)^\circ
 \qquad\text{or}\qquad
 D=\frac1q Z_q(X),
\]
we have
\[
 \log N\left(D,\frac{t}{\sqrt q}\B\right)
 \le C\frac q{t^2}
       \log\left(\e+\frac{nt^2}q\right),
 \qquad t\ge C_0.
\]
We also obtain the corresponding small-scale covering
estimates. These orders are optimal in the worst case,
in the nontrivial range of the parameters.

Although the estimates for the body and its polar have
the same form after normalization, their proofs use
opposite directions of our Gaussian comparison.
For the polar body we combine the lower comparison with
scalar moment estimates, whereas for the body itself
we use the upper comparison to control the probability
of translates of a common convex set.

These results also allow us to study the geometry of the
subgaussian body. The question of Milman on the existence
of subgaussian directions was recently answered by Letwin
and Mikulincer \cite{LM}. Motivated by this development,
Giannopoulos, Pafis and Tziotziou \cite{GPT} investigated
the volume, mean width and projections of the body
\[
 \Psi_2(K)=\conv\bigcup_{q\ge1}
                       \frac{Z_q(X_K)}{\sqrt q},
\]
whose support function is equivalent to the $\psi_2$-norm
of the corresponding linear functional.

In Corollary~\ref{cor:psi2}, using our estimates for the
individual centroid bodies, we determine the Euclidean
covering numbers of $\Psi_2(K)$ at every scale. In the
isotropic normalization $\Cov(X_K)=I$, we obtain
\[
 \log N(\Psi_2(K),t\B)
 \le C
 \begin{cases}
 n\log(C/t),&0<t\le1,\\[1mm]
 \displaystyle\frac n{t^2}\log(\e+t),&t\ge1.
 \end{cases}
\]
The covering logarithm vanishes for $t\ge C\sqrt n$,
and the orders above are attained, up to numerical
changes of scale, by isotropic crosspolytopes.

\paragraph{9. Random sections with log-concave rows.}
A classical problem in asymptotic geometric analysis is
to estimate the Euclidean diameter of the intersection
of a convex body with a random subspace.

If $\Gamma$ is an $N\times n$ standard Gaussian matrix,
the classical low-$M^*$ estimate gives
\[
 \diam(K\cap\ker\Gamma)\le C\frac{w(K)}{\sqrt N}
\]
with high probability; see \cite{Gordon,RV}.
For more general random matrices, Mendelson
\cite{Mendelson} developed a small-ball approach which
replaces concentration assumptions by estimates for
the associated empirical process.

What is the optimal analogue of the Gaussian low-$M^*$
estimate when the rows are independent isotropic
log-concave vectors?

Combining Mendelson's approach with the upper half of
our Gaussian comparison, we show in Theorem~\ref{thm:low}
that for every symmetric convex body $K$,
\[
 \diam(K\cap\ker\Gamma)
 \le Cw(K)\min\left\{
 1,\frac1{\sqrt N}+\frac{\sqrt{\log(\e n)}}N
 \right\}
\]
with probability at least $1-2\e^{-cN}$.

This order is optimal as a uniform bound in terms of
Gaussian width over all isotropic log-concave row laws
and all symmetric convex bodies. In particular, the
Gaussian order is recovered as soon as $N$ is at least
of order $\log(\e n)$, whereas the additional term
cannot be removed in general.

For ellipsoids, the Gaussian order $Cw(K)/\sqrt N$
holds throughout the entire range of $N$, since the
relevant empirical complexity is already controlled
by the covariance.

\paragraph{10. Gaussian approximation of matrix means.}
Quantitative central limit theorems in Wasserstein
distance provide estimates for the approximation of
normalized sums by Gaussian vectors. In particular,
Stein kernel methods yield bounds with optimal dependence
on the sample size and the dimension under spectral-gap
assumptions; see Courtade, Fathi and Pananjady \cite{CFP}.
For sums of random matrices, a different approach
to Gaussian approximation of spectral quantities
was developed by Brailovskaya and van Handel
\cite{BvH}. Here we are interested instead in
a common coupling which simultaneously controls
matrix norms and all deterministic linear
compressions.
For random matrices, however, it is often important to
control errors simultaneously in different directions,
rather than only their total Euclidean size. One may,
for example, wish to approximate the singular values,
the operator norm, or the action of the matrix on
prescribed subspaces.

Let
\[
 S_m=\frac1{\sqrt m}\sum_{i=1}^m Y_i
\]
be a normalized sum of independent centered log-concave
random matrices satisfying the covariance condition of
Corollary~\ref{cor:matrixmean}, and let $\Sigma$ denote
its covariance matrix upon vectorization.
If $G_\Sigma$ is a Gaussian matrix with the same
covariance, our main theorem gives a single coupling
such that
\[
 \E\|S_m-G_\Sigma\|_{\HS}^2
 \le\frac{C_\Lambda}{m}\tr\Sigma.
\]
By Mirsky's inequality \cite{Mirsky}, the same bound
holds for the expected sum of the squared differences
of the corresponding singular values.

More importantly, the matrix form of our coupling
controls every deterministic left and right compression
simultaneously. For any compatible deterministic
matrices $A$ and $B$, we have
\[
 \E\|A(S_m-G_\Sigma)B\|_{\HS}^2
 \le\frac{C_\Lambda}{m}
       \E\|AG_\Sigma B\|_{\HS}^2.
\]

For expectations of matrix norms, the two-sided
convex comparison yields the relative estimate
\[
 (1-\varepsilon)\E\|G_\Sigma\|
 \le\E\|S_m\|
 \le(1+\varepsilon)\E\|G_\Sigma\|,
\]
whenever
\[
 m\ge C_\Lambda\varepsilon^{-2}
               \log(\e\,\operatorname{rank}\Sigma).
\]
For the operator norm, we also give a refined estimate
in terms of the effective ranks of the row and
column covariance matrices.

\paragraph{11. Concentration and empirical approximation.}
Bizeul \cite[Conjecture~2]{BizeulLS} asked whether the
log-Sobolev constant of a log-concave measure is controlled
by the subgaussian norms of its linear functionals.
This conjecture was recently resolved in \cite{OAIlogsob}.
Although a general isotropic log-concave measure need not
satisfy a log-Sobolev inequality, we ask whether one can
obtain such an inequality on a convex set of large measure.

For the normalized sum $S_m$,
Theorem~\ref{thm:convex-restriction} gives a symmetric
convex body $\Omega$ such that
\[
 \Pp(S_m\in\Omega)\ge1-\varepsilon,\qquad
 C_{\rm LS}\big(\mathcal L(S_m\mid S_m\in\Omega)\big)
 \le C\left(1+\frac{\log(\e n/\varepsilon)}m\right).
\]
The bound is optimal up to numerical constants.
In particular, when $m\ge\log(\e n)$, we obtain a
dimension-free log-Sobolev inequality on a convex set
of probability at least $1-\e^{-m}$.
The proof combines our upper Gaussian comparison with
the convex reweighting lemma of Song and Zhang
\cite{SZmodified}.

Adamczak, Litvak, Pajor and Tomczak-Jaegermann
\cite{ALPT} obtained optimal estimates for the empirical
covariance matrix of isotropic log-concave vectors.
Their general covariance estimation theorem, together
with KLS, gives the same order for isotropic Lipschitz
images. More precisely, for independent isotropic images
$Z_1,\ldots,Z_N$ of isotropic log-concave vectors under
maps of uniformly bounded Lipschitz constant, we have
\[
 \left\|\frac1N\sum_{i=1}^N Z_i\otimes Z_i-I\right\|_{\op}
 \le C\sqrt{\frac nN},
 \qquad N\ge n,
\]
with probability at least $1-2\e^{-c\sqrt n}$;
see Remark~\ref{rem:empirical}.

We also consider the corresponding problem for arbitrary
Lipschitz functions, rather than linear functionals.
Let $Y_1,\ldots,Y_N$ be independent copies of $S_m$
and let $\mathcal F$ be a finite family of $1$-Lipschitz
functions satisfying $\E f(S_m)^2=1$.
Combining Theorem~\ref{thm:convex-restriction} with
the concentration estimates under the Poincar\'e
inequality \cite{BobkovLedoux}, we obtain
\[
 \E\sup_{f\in\mathcal F}
 \left|\frac1N\sum_{i=1}^N f(Y_i)^2-1\right|
 \le C\left(
 \sqrt{\frac qN}+\frac qN
 \left(1+\frac{\min\{q,\log(\e n)\}}m\right)
 \right),
\]
where $q=\log(2|\mathcal F|)$; see
Corollary~\ref{cor:empirical-lipschitz}.
In particular, the Gaussian rate is recovered whenever
$m\ge\min\{q,\log(\e n)\}$, without any convexity or
homogeneity assumption on the functions.

\section{Preliminaries}\label{sec:prelim}

We use the convention that the Poincar\'e constant $T$ of
a law $\mu$ is the least constant for which
\[
 \Var_\mu f\le T\int|\nabla f|^2\,d\mu
\]
for every smooth Lipschitz function. 
We use the dimension-free Poincar\'e theorem
\cite{SZKLS,KLS} and Bourgain's slicing theorem as
external results. The slicing problem was resolved
by Klartag and Lehec \cite{Slicing}, building on
the breakthrough of Guan \cite{Guan}.
For subsequent proofs we refer to
\cite{BizeulSlicing,BrazitikosSlicing,KLSlicingNote,
KippMilmanSlicing}, and for related developments
based on thin-shell estimates to
\cite{KLThinShell,BrazitikosMilman}.
By whitening on the linear span of the support, the
Poincar\'e constant of a centered log-concave vector with
covariance at most $\Lambda I$ is bounded by $C\Lambda$. For background on asymptotic convex geometry and isotropic
log-concave measures we refer to
\cite[Chapters~1 and~2]{BGVV}.

\subsection{Matrix concentration}
Our first task is to estimate the fluctuations of the
sum of the conditional covariances along a single chain.
Only their expectations need to satisfy a decay condition.

\begin{lemma}\label{lem:trace-exponential}
Let $K_0,\ldots,K_N$ be deterministic positive semidefinite
matrices. Let $A_0,\ldots,A_{N-1}$
be random symmetric matrices satisfying
\[
 0\preceq A_t\preceq2hI,\qquad
 \E A_t=K_t-K_{t+1}\succeq\kappa hK_t,
\]
where $0<h\le1$ and $0<\kappa\le1$.
Then, for every symmetric matrix $H$ and every
$|\lambda|\le\kappa/8$, we have
\begin{equation}\label{eq:matrixmgf}
 \E\tr\exp\left(H+\lambda\sum_{t=0}^{N-1}A_t\right)
 \le
 \tr\exp\left(
 H+\left(\lambda+\frac{8\lambda^2}{\kappa}\right)
 (K_0-K_N)\right).
\end{equation}
In particular,
\begin{equation}\label{eq:centered-mgf}
 \E\tr\exp\left(
 H+\lambda\sum_{t=0}^{N-1}(A_t-\E A_t)\right)
 \le
 \tr\exp\left(H+
 \frac{8\lambda^2}{\kappa}(K_0-K_N)\right).
\end{equation}
No independence between the matrices $A_t$ is required.
\end{lemma}

\begin{proof}

Our aim is to bound the remainder after the linear term in
the trace exponential. The same estimate must hold for both
signs of $\lambda$. By convexity and differentiation at zero,
\[
 \tr e^{A+B}\ge\tr(e^A(I+B)).
\]
Put $Q_t=\sum_{s=t}^{N-1}A_s$ and
$d_t=\E\tr(e^{H+\lambda Q_t}-e^H-\lambda e^HQ_t)$.

The preceding inequality gives $d_t\ge0$. Applying it with
$A=H+\lambda Q_t$ and $B=-\lambda A_t$ gives
\[
 \tr e^{H+\lambda Q_{t+1}}\ge\tr e^{H+\lambda Q_t}
                 -\lambda\tr(e^{H+\lambda Q_t}A_t).
\]
Subtracting the linear term, we obtain
\[
 d_t-d_{t+1}\le
 \lambda\E\tr\big[(e^{H+\lambda Q_t}-e^H)A_t\big].
\]
Set $\theta=\kappa h/2$ and $U=\lambda A_t/\theta$.
As $\|U\|_{\op}\le1/2$, we have $\log(I-U)\succeq-U-U^2$.
By the Golden--Thompson inequality \cite{Golden,Thompson}
and the tangent inequality we have
\begin{align*}
 \tr\big(e^{H+\lambda Q_t}(I-U)\big)
 &\ge\tr e^{H+\lambda Q_t+\log(I-U)}\\
 &\ge\tr\big[e^H(I+\lambda Q_t-U-U^2)\big].
\end{align*}

Move the term involving $U$ on the left to the other side,
take expectations and multiply by $\theta$. Since
$\theta U=\lambda A_t$ and $A_t^2\preceq2hA_t$, this gives
\begin{align*}
 d_t-d_{t+1}
 &\le\theta d_t+\theta\E\tr(e^HU^2)\\
 &\le\theta d_t+\frac{2h\lambda^2}{\theta}
                   \tr(e^H(K_t-K_{t+1})).
\end{align*}
We claim that $d_t\le(8\lambda^2/\kappa)\tr(e^H(K_t-K_N))$.
This holds at $t=N$. Assuming it at $t+1$, we obtain
\begin{align*}
 (1-\theta)d_t
 &\le\frac{8\lambda^2}{\kappa}\tr\big[
 e^H(K_t-K_N-\tfrac12(K_t-K_{t+1}))\big]\\
 &\le(1-\theta)\frac{8\lambda^2}{\kappa}
                  \tr(e^H(K_t-K_N)),
\end{align*}
where $K_t-K_{t+1}\succeq2\theta(K_t-K_N)$.
At $t=0$, since $\E Q_0=K_0-K_N$, we conclude that
\begin{align*}
 \E\tr e^{H+\lambda Q_0}
 &\le\tr\big[e^H(I+(\lambda+8\lambda^2/\kappa)(K_0-K_N))\big]\\
 &\le\tr\exp\big(H+(\lambda+8\lambda^2/\kappa)(K_0-K_N)\big).
\end{align*}
The second estimate follows by replacing $H$ with
$H-\lambda(K_0-K_N)$.
\end{proof}

\section{The Gaussian resampling kernel}\label{sec:resampling}
Let $\mu$ be a log-concave probability measure and let $h>0$.
We denote by $\gamma_h$ the centered Gaussian density with
covariance matrix $hI$. Our comparison theorem relies on the
operators defined by
\[
T_hf(y)
=
\frac{\displaystyle\int f(z)\gamma_h(y-z)\,d\mu(z)}
{\displaystyle\int\gamma_h(y-z)\,d\mu(z)},
\qquad
 Pf=\gamma_h*T_hf.
\]
In the sampling literature this operator is the proximal
sampler of Lee, Shen and Tian \cite{LST}. See also
\cite{CCSW,KO} for the spectral contraction estimate.
We give the elementary estimates we need, in the notation
used throughout the proof.
By Fubini's theorem and the symmetry of $\gamma_h$,
\begin{align*}
 \int f(\gamma_h*g)\,d\mu
 &=\int g(y)\big(\gamma_h*(f\mu)\big)(y)\,dy\\
 &=\int (T_hf)g\,d(\mu*\gamma_h).
\end{align*}
It follows that
\[
 \int fPg\,d\mu
 =\int (T_hf)(T_hg)\,d(\mu*\gamma_h)
 =\int gPf\,d\mu,
\]
which means that $P$ is symmetric on $L_2(\mu)$. Moreover,
since $T_h1=1$, we have $P1=1$ and
\[
 \int Pf\,d\mu=\int fP1\,d\mu=\int f\,d\mu.
\]
\begin{lemma}
\label{lem:resampling}
Assume that $\mu$ has Poincar\'e constant at most $T$.
For every Lipschitz function $f$ we have
\begin{align}
 \Lip(Pf)&\le\Lip(f),\label{eq:lipP}\\
 P(f^2)-(Pf)^2&\le2h\Lip(f)^2,\label{eq:varP}\\
 \operatorname{Var}_\mu(Pf)
 &\le\left(\frac{T}{T+h}\right)^2
 \operatorname{Var}_\mu(f).\label{eq:gapP}
\end{align}
\end{lemma}

\begin{proof}
One may first use smooth functions and then mollify
Lipschitz inputs. On lower-dimensional supports the gradient
in the Poincar\'e inequality is the intrinsic gradient.
Both operators $T_h$ and $T_h^*$ are integrations against
probability measures of the form
\[
 d\nu_y(z)=\frac{\gamma_h(y-z)\,d\nu(z)}
                        {\int\gamma_h(y-w)\,d\nu(w)}.
\]
For $T_h$ take $\nu=\mu$, and for $T_h^*$ take Lebesgue
measure (in which case $\nu_y$ is Gaussian with covariance
$hI$). In both cases Brascamp--Lieb gives
\[
 \operatorname{Var}_{\nu_y}(f)\le
 h\int|\nabla f|^2\,d\nu_y.
\]
In particular, $\Cov(\nu_y)\preceq hI$.

We denote either operator by $S$ in the following
calculation. Differentiating the numerator and denominator
of $Sf(y)=\int f\,d\nu_y$ gives
\[
 h\nabla Sf(y)=\int zf(z)\,d\nu_y(z)
 -\left(\int z\,d\nu_y(z)\right)
  \left(\int f\,d\nu_y\right).
\]
For every unit vector $\theta$, Cauchy--Schwarz and the
covariance bound imply
\begin{align*}
 h^2|\langle\nabla Sf(y),\theta\rangle|^2
 &\le\operatorname{Var}_{\nu_y}(f)
       \operatorname{Var}_{\nu_y}(\langle z,\theta\rangle)\\
 &\le h\operatorname{Var}_{\nu_y}(f).
\end{align*}
Taking the supremum over $\theta$ and using Brascamp--Lieb
once more, we obtain the two estimates
\begin{equation}\label{eq:half-step}
 h|\nabla Sf|^2\le S(f^2)-(Sf)^2
                    \le hS(|\nabla f|^2).
\end{equation}
The first inequality and the last bound show that both
operators contract Lipschitz constants. Since $P=T_h^*T_h$,
this proves \eqref{eq:lipP}. Furthermore,
\begin{align*}
 P(f^2)-(Pf)^2
 &=T_h^*\big(T_h(f^2)-(T_h f)^2\big)+T_h^*((T_h f)^2)-(T_h^*T_h f)^2\\
 &\le h\Lip(f)^2+h\Lip(T_h f)^2
 \le2h\Lip(f)^2.
\end{align*}
Here we applied the upper estimate in \eqref{eq:half-step}
first to $T_h$ and then to $T_h^*$. This proves
\eqref{eq:varP}.

For the last estimate (cf. \cite{CCSW,KO}), use the
lower estimate in \eqref{eq:half-step} with $S=T_h^*$
and input $g$. Integrating with
respect to $\mu$ and using its Poincar\'e inequality gives
\begin{align*}
 \frac hT\operatorname{Var}_\mu(T_h^*g)
 &\le h\int|\nabla T_h^*g|^2\,d\mu\\
 &\le\int g^2\,d(\mu*\gamma_h)-\int(T_h^*g)^2\,d\mu\\
 &=\operatorname{Var}_{\mu*\gamma_h}(g)
       -\operatorname{Var}_\mu(T_h^*g).
\end{align*}
In the last identity we used
$\int T_h^*g\,d\mu=\int g\,d(\mu*\gamma_h)$.
Thus
\[
 \operatorname{Var}_\mu(T_h^*g)
 \le\frac T{T+h}\operatorname{Var}_{\mu*\gamma_h}(g).
\]
By density this holds on $L_2(\mu*\gamma_h)$. On the
corresponding mean-zero spaces,
$\|P\|=\|T_h\|^2=\|T_h^*\|^2\le T/(T+h)$.
Squaring the norm estimate proves \eqref{eq:gapP}.
\end{proof}

\begin{remark}
Note that \eqref{eq:gapP} is more general and does not use log-concavity.
\end{remark}

\subsection{Splitting the covariance}

We first study how the covariance changes under successive
applications of $P$. It will be convenient to allow a
Lipschitz map as the initial function. Let $\mu$ be a
log-concave measure on $\R^d$ with Poincar\'e constant at
most $T$, and let $b:\R^d\to\R^n$ be a $\sqrt R$-Lipschitz
map such that $\int b\,d\mu=0$. In the main comparison
we take $b=\id$ and $R=1$. The more general choice will
give the extension in Remark~\ref{rem:images}.

For every integer $t\ge0$, set
\[
 u_t=P^t b,\qquad K_t=\int u_t\otimes u_t\,d\mu,
\]
where $P$ acts componentwise. Since $P$ preserves $\mu$
and contracts Lipschitz constants, each $u_t$ is centered
and $\sqrt R$-Lipschitz. Applying \eqref{eq:gapP} to
$\langle u_t,\theta\rangle$ for $\theta\in S^{n-1}$ gives
\[
 \langle K_{t+1}\theta,\theta\rangle
 \le\left(\frac{T}{T+h}\right)^2
      \langle K_t\theta,\theta\rangle.
\]
Thus, for $0<h\le1$,
\[
 K_{t+1}\preceq(1-ch)K_t,\qquad
 K_t\preceq\e^{-cth}K_0,
\]
where $c>0$ depends only on an upper bound for $T$.

It remains to measure the loss of covariance in each step.
Let
\[
 A_t=P(u_t\otimes u_t)-u_{t+1}\otimes u_{t+1}.
\]
For every $\theta\in S^{n-1}$, the quadratic form of $A_t$
is the variance of $\langle u_t,\theta\rangle$ under one
application of $P$. By \eqref{eq:varP} and preservation
of the measure,
\begin{equation}\label{eq:covsplit}
 0\preceq A_t\preceq2RhI,\qquad
 \int A_t\,d\mu=K_t-K_{t+1},\qquad
 K_{t+1}\preceq(1-ch)K_t.
\end{equation}
In particular,
\[
 K_t=K_0-\sum_{s=0}^{t-1}\int A_s\,d\mu
 \succeq K_0-2RthI.
\]
If $R=1$ and $K_0=I$, then $K_t\succeq I/2$ for
$th\le1/4$. Consequently,
\begin{equation}\label{eq:earlycov}
 \int A_t\,d\mu\succeq chI\qquad(th\le1/4).
\end{equation}
The same conclusion holds after averaging \eqref{eq:covsplit}
over a family of measures and maps, provided the averaged
initial covariance is $I$, the Lipschitz constants are at
most one, and their Poincar\'e constants have a common bound.

\subsection{Successive averaging}

Our aim is to express a normalized sum as a sum of small
increments whose means and covariance matrices we can
control. We allow independent summands, with possibly
different laws, and also the conditional laws and maps
that will appear in the applications.

More precisely, let the pairs $(\Theta_i,X_i)$ be independent,
let $\mu_i$ denote the conditional law of $X_i$ given
$\Theta_i$, and let $b_i$ be a Lipschitz map which may
depend on $\Theta_i$. Assume that each $\mu_i$ is log-concave,
with Poincar\'e constant at most $T$, and that the $b_i$ are
centered with respect to their corresponding $\mu_i$ and have
Lipschitz constants bounded by $\sqrt R$. All these bounds
are uniform in the parameters. We write
\[
 \Sigma=\frac1m\sum_{i=1}^m\E[b_i(X_i)\otimes b_i(X_i)].
\]
We apply the preceding
construction to each measure and set
\[
 \nu=\mu_1\otimes\cdots\otimes\mu_m,\qquad
 \mathsf P=P_1\otimes\cdots\otimes P_m,\qquad
 U_t(x)=\frac1{\sqrt m}\sum_{i=1}^m u_t^{(i)}(x_i),
 \quad u_t^{(i)}=P_i^t b_i.
\]
Note that $\mathsf P U_t=U_{t+1}$ and $U_t$ is
$\sqrt R$-Lipschitz by Cauchy--Schwarz. In this section,
$K_t^{(i)}$ means the matrix from the preceding subsection
averaged over $\Theta_i$. Centering gives
\[
 \E\int|U_t|^2\,d\nu
 =\frac1m\sum_i\tr K_t^{(i)}
 \le\e^{-cth}\tr\Sigma.
\]
Choose $0<h<1/2$ and
\[
 N=\left\lceil h^{-1}\log(1/h)\right\rceil,
\]
so that $Nh\to\infty$ and $Nh^{3/2}\to0$.
With the parameters fixed, start with $x_N$ of law $\nu$.
At step $t=N-1,\ldots,0$, apply $\mathsf P$ to $x_{t+1}$
to obtain $x_t$. First take $y=x_{t+1}+\sqrt hG$ in the
product space, and then choose $x_t$ from the posterior
$\nu_y$. Let
\[
 \mathcal F_t=\sigma(\Theta_1,\ldots,\Theta_m,x_N,\ldots,x_t).
\]
By the definition of $\mathsf P$,
\[
 \E[f(x_t)\mid\mathcal F_{t+1}]=\mathsf P f(x_{t+1}).
\]
Conditionally on the parameters, each $x_t$ has law $\nu$,
because $\mathsf P$ preserves $\nu$. The sequence
$U_N(x_N),\ldots,U_0(x_0)$ is a martingale in the indicated
order, since $\mathsf P U_t=U_{t+1}$.
\begin{lemma}\label{lem:increments}
For $0\le t<N$, put $Y_t=U_t(x_t)-U_{t+1}(x_{t+1})$.
Then
\[
 \begin{gathered}
 U_0(x_0)=U_N(x_N)+\sum_{t=0}^{N-1}Y_t,\qquad
 U_0(x_0)\stackrel d=\frac1{\sqrt m}\sum_i b_i(X_i),\\
 \E|U_N(x_N)|^2\le\e^{-cNh}\tr\Sigma=o(1).
 \end{gathered}
\]
Moreover,
\begin{equation}\label{eq:increments}
 \E[Y_t\mid\mathcal F_{t+1}]=0,\qquad
 \E[Y_t\otimes Y_t\mid\mathcal F_{t+1}]=B_t
 :=\frac1m\sum_i A_t^{(i)}(x_{t+1,i}).
\end{equation}
For each $t$, the matrices in the last average are independent
even without conditioning, and
\begin{equation}\label{eq:average-covsplit}
 0\preceq B_t\preceq2RhI,\qquad
 \E B_t=\frac1m\sum_i(K_t^{(i)}-K_{t+1}^{(i)}).
\end{equation}
Finally, for fixed input dimensions, $n,m,T,R$,
\begin{equation}\label{eq:thirdmoments}
 \sum_{t=0}^{N-1}\E|Y_t|^3=o(1).
\end{equation}
\end{lemma}

\begin{proof}
The first assertions follow by telescoping and conditional
independence in the product kernel. Independence across $i$
also holds after averaging, since the parameters are independent
and each coordinate chain uses its own randomness.
For the third moments, conditional on the parameters the pairs
$(x_t,y)$ and $(x_{t+1},y)$ have the same law, by posterior
resampling. Both differences $x_t-y$ and $x_{t+1}-y$ thus
have law $N(0,hI)$ in the product space of dimension $D$.
Subtracting the predictable vector $U_t(x_{t+1})$ before
centering and applying conditional Jensen, we get
\[
 \E|Y_t|^3\le8\E|U_t(x_t)-U_t(x_{t+1})|^3
 \le8R^{3/2}\E|x_t-x_{t+1}|^3\le C_{D,R}h^{3/2}.
\]
Now use $Nh^{3/2}\to0$.
\end{proof}

\begin{lemma}[Gaussian replacement]\label{lem:replacement}
Let $Y_t$ be martingale differences with conditional
covariance matrices $B_t$, revealed in the order
$N-1,\ldots,0$. Assume that
\[
 \sum_t\E|Y_t|^3=o(1),
 \qquad
 \sum_t\E|Y_t|^2=O(1).
\]
Suppose that $R_t\succeq0$ are predictable matrices whose
sum is deterministic and converges to $C$.
Then every weak limit $Z$ of $\sum_tY_t$ satisfies
\begin{equation}\label{eq:replacement}
 \begin{aligned}
 Z&\preceq_{\rm cx} C^{1/2}G
 &&\text{if }B_t\preceq R_t,\\
 C^{1/2}G&\preceq_{\rm cx} Z
 &&\text{if }R_t\preceq B_t.
 \end{aligned}
\end{equation}
The two comparisons may use different matrices $R_t$.
\end{lemma}

\begin{proof}
First let $f$ be smooth, convex and Lipschitz with bounded
third derivative. For $0\le t\le N$ write
\[
 \Phi_t=\E f\left(\sum_{j\ge t}Y_j+
                         \left(\sum_{j<t}R_j\right)^{1/2}G\right),
\]
where $G$ is independent. Our aim is to compare $\Phi_0$ with
$\Phi_N$. At step $t$ put $x=\sum_{j>t}Y_j$ and
$A=\sum_{j<t}R_j$. Both are predictable, the latter because
$\sum_jR_j$ is deterministic.

Conditionally on the past, $Y_t$ and $B_t^{1/2}G'$ (with $G'$
independent standard Gaussian) have the same mean and covariance.
Their third moments satisfy
\[
 \E_{G'}|B_t^{1/2}G'|^3\le C(\tr B_t)^{3/2}
 \le C\E[|Y_t|^3\mid\mathcal F_{t+1}].
\]
Thus Taylor expansion at $x+A^{1/2}G$, conditionally also on
$G$, cancels both the linear and quadratic terms and gives
\begin{align*}
 \Phi_t&=\E f(x+A^{1/2}G+B_t^{1/2}G')+O_f(\E|Y_t|^3)\\
 &=\E f(x+(A+B_t)^{1/2}G)+O_f(\E|Y_t|^3).
\end{align*}
If $B_t\preceq R_t$, conditional Jensen permits us to replace
$B_t$ by $R_t$ on the right, giving
$\Phi_t\le\Phi_{t+1}+C_f\E|Y_t|^3$. If $R_t\preceq B_t$,
the same argument gives the reverse inequality up to the
same error. Summing over $t$ and using $\sum_t\E|Y_t|^3=o(1)$
therefore compares $\E f(\sum_tY_t)$ with
$\E f((\sum_tR_t)^{1/2}G)$ in the required direction, up to $o(1)$.

By orthogonality the sums of the increments are bounded in
$L_2$, so we may pass to weak limits in Lipschitz expectations.
Gaussian smoothing and increasing finite maxima of affine
minorants extend the comparison to all convex functions.
\end{proof}

\begin{remark}[The exact comparison of Harg\'e]\label{rem:harge}
Before treating normalized sums, we illustrate the replacement
argument in a case where no covariance correction is needed.
Suppose that $X$ is centered and has log-concave density
relative to the standard Gaussian law. We want to prove
$X\preceq_{\rm cx}G$. Take $m=1$ and $b=\id$ in
Lemma~\ref{lem:increments}. It suffices to find deterministic
upper bounds for the conditional covariances with sum tending
to $I$.

Put $a=(1+h)^{-1}$. The conditional law given
$X+\sqrt h\,G=y$ now has curvature at least $1+1/h$ in the
sense that its density relative to the Gaussian with covariance
$haI$ is log-concave. Thus in the $T_h$ half of
Lemma~\ref{lem:resampling}, Brascamp--Lieb gives
\[
 T_h(f^2)-(T_h f)^2\le ha\Lip(f)^2,\qquad
 h|\partial_u T_h f|\le
 \sqrt{ha}\,\sqrt{ha\Lip(f)^2}=ha\Lip(f)
\]
for each unit vector $u$. In the Gaussian half the constant
remains $h$. Consequently,
\[
 \Lip(Pf)\le a\Lip(f),\qquad
 P(f^2)-(Pf)^2\le h(a+a^2)\Lip(f)^2=(1-a^2)\Lip(f)^2.
\]
Applying the second bound to $\langle P^t b,u\rangle$,
whose Lipschitz constant is at most $a^t$, gives
\[
 B_t\preceq R_t:=(1-a^2)a^{2t}I,\qquad
 \sum_{t=0}^{N-1}R_t=(1-a^{2N})I\longrightarrow I.
\]
Here $N\log(1+h)\to\infty$ since $Nh\to\infty$.
Lemma~\ref{lem:replacement} proves the assertion.
The required Poincar\'e bound follows directly from
Brascamp--Lieb, so this argument does not use KLS.
\end{remark}

\section{Proof of the main comparison}\label{sec:upper}

Our first aim is to construct a coupling with the required
convex orders and with
\begin{equation}\label{eq:trace-goal}
 \E|S_m-Z_{m,\delta}|^2
 \le C_\Lambda\frac{\tr\Sigma}{m}\e^{-c_\Lambda m\delta^2}.
\end{equation}
At the end of the proof we shall see why this estimate, applied
in every system of linear coordinates, gives a single coupling
satisfying the matrix inequality \eqref{eq:matrix-coupling}.

\begin{proof}[Proof of Theorem~\ref{thm:two-sided}]
We may assume that $\Sigma\succ0$. Indeed, if $u\in\ker\Sigma$,
then $\sum_i\E\langle X_i,u\rangle^2=0$, so that all the
summands belong almost surely to the range of $\Sigma$.
The case $\Sigma=0$ is immediate. Throughout the proof
$c,C$ may depend on $\Lambda$.

\paragraph{Step 1. Reduction to a problem about small increments.}
We apply Lemma~\ref{lem:increments} with the identity maps
to the vectors $\Sigma^{-1/2}X_i$. Their average covariance
is $I$ and their conditional covariances are bounded by
$\Lambda I$. Thus, by KLS, their conditional Poincar\'e
constants are bounded by $C\Lambda$.

We now multiply the increments by $\Sigma^{1/2}$ and denote
the resulting increments by $Y_t$ and their conditional
covariances by $B_t$. The reason for returning at this point
to the original coordinates is that we want to measure the
cost of changing the increments in these coordinates.

By Lemma~\ref{lem:increments}, the sum $\sum_tY_t$ converges
in distribution to $S_m$ as $h\downarrow0$, and
\begin{equation}\label{eq:starting}
 \begin{gathered}
  0\preceq B_t\preceq2h\Sigma,\qquad
  \sum_t\E B_t\preceq\Sigma,\qquad
  \sum_t\E B_t\longrightarrow\Sigma,\\
  \sum_t\E|Y_t|^3=o(1).
 \end{gathered}
\end{equation}
We take $h\downarrow0$ so that $J=1/(4h)$ is an integer.
Recall that the increments are revealed in the order
$N-1,\ldots,0$. By \eqref{eq:earlycov}, averaged over
the summands, there is a constant $0<b<1/8$ such that
\begin{equation}\label{eq:reserved}
 4b\Sigma\preceq J\E B_t\preceq\tfrac12\Sigma
 \qquad(0\le t<J).
\end{equation}

If the sum of the $B_t$ were deterministic, we could apply
Lemma~\ref{lem:replacement} directly. Our aim is therefore
to construct martingale differences $Y'_t$ on the same
possibly enlarged filtration, with conditional covariances
$B'_t$, and predictable matrices $R_t\succeq0$ such that
\begin{equation}\label{eq:budget}
 \sum_tR_t=\sum_t\E B_t,\qquad
 (1-\delta)R_t\preceq B'_t\preceq(1+\delta)R_t.
\end{equation}
In addition, we want
\begin{equation}\label{eq:cost-goal}
 \sum_t\E|Y_t-Y'_t|^2\le C\beta\tr\Sigma,\qquad
 \sum_t\E|Y'_t|^3=o(1),\qquad
 \beta=\frac1m\e^{-c_0m\delta^2},
\end{equation}
where $c_0>0$ will be fixed below.

We reserve the last $J$ steps for correcting the covariance.
Write
\[
 Q=\sum_{t=J}^{N-1}B_t.
\]
If we kept all the preceding increments, we would like to
take $R_t=\E B_t-(Q-\E Q)/J$ for $t<J$. These matrices may
fail to be positive semidefinite. We first estimate the
fluctuations of $Q$ and of the individual $B_t$. We will then
stop adding covariance in directions in which the accumulated
excess is too large.

\paragraph{Step 2. A weighted estimate for the fluctuations.}
We set $s=b\delta/2$. For the two choices
\[
 A=Q-\E Q\qquad\text{and}\qquad
 A=J(B_t-\E B_t),\quad t<J,
\]
we claim that, for every bounded random symmetric matrix $H$
and every $\varepsilon>0$,
\begin{equation}\label{eq:weighted}
 \begin{aligned}
 \E\tr(HA)
 &\le s\,\E\tr|\Sigma^{1/2}H\Sigma^{1/2}|\\
 &\quad+\varepsilon\E\tr(\Sigma H^2)
       +C_\varepsilon\beta\tr\Sigma .
 \end{aligned}
\end{equation}
Here $|M|=(M^2)^{1/2}$ for symmetric $M$. The matrix $H$ may
depend on the whole sequence of increments. This will allow
us to use \eqref{eq:weighted} twice, with a different choice
of $H$ at each stage of the construction.

Write $\bar A=\Sigma^{-1/2}A\Sigma^{-1/2}$. We first show that
\begin{equation}\label{eq:weighted-mgf}
 \E\tr\exp(\log\Sigma+\lambda m\bar A)
 \le\e^{Cm\lambda^2}\tr\Sigma,\qquad |\lambda|\le c.
\end{equation}
For $A=Q-\E Q$, put $Q_i=\sum_{t\ge J}A_t^{(i)}(x_{t+1,i})$,
where $A_t^{(i)}$ are the matrices in the whitened coordinates
of Lemma~\ref{lem:increments}. Then
\[
 m\bar A=\sum_i(Q_i-\E Q_i),\qquad
 \E Q_i=K_J^{(i)}-K_N^{(i)},\qquad
 \sum_i\E Q_i\preceq mI.
\]
By \eqref{eq:covsplit} and stationarity, the hypotheses of
Lemma~\ref{lem:trace-exponential} hold for each $i$, after
averaging over $\Theta_i$. The $Q_i$ are independent.
Conditioning successively on all the other chains, we may
therefore use \eqref{eq:centered-mgf} to obtain
\begin{align*}
 \E\tr\exp\left(\log\Sigma+\lambda\sum_i(Q_i-\E Q_i)\right)
 &\le\tr\exp\left(\log\Sigma+C\lambda^2\sum_i\E Q_i\right)\\
 &\le\e^{Cm\lambda^2}\tr\Sigma.
\end{align*}
For the second choice of $A$, use the same argument with
$Q_i=JA_t^{(i)}(x_{t+1,i})$. Indeed $0\preceq Q_i\preceq I/2$,
so the one-step case of the lemma applies with step size
$1/4$, initial matrix $\E Q_i$ and final matrix zero.
This proves \eqref{eq:weighted-mgf}.

To deduce \eqref{eq:weighted}, let $(u_i)$ be an orthonormal
eigenbasis of $\Sigma^{1/2}H\Sigma^{1/2}$, with eigenvalues $p_i$.
Put $a_i=\langle\bar A u_i,u_i\rangle$ and
$w_i=\langle\Sigma^{-1}u_i,u_i\rangle$. Then
\[
 \tr(HA)=\sum_i p_i a_i,\qquad
 \tr(\Sigma H^2)=\sum_i w_i p_i^2.
\]
By the scalar inequality
$p_i a_i\le s|p_i|+\varepsilon w_i p_i^2+
 (|a_i|-s)_+^2/(4\varepsilon w_i)$,
it suffices to show that
\[
 \E\sum_i\frac{(|a_i|-s)_+^2}{w_i}\le C\beta\tr\Sigma.
\]
The important point is that the basis can be random. Indeed,
by Jensen for $\log$ and then for the exponential, pointwise,
\begin{align*}
 \sum_i\frac{\e^{\lambda ma_i}}{w_i}
 &\le\sum_i\exp\langle(\log\Sigma+\lambda m\bar A)u_i,u_i\rangle\\
 &\le\tr\exp(\log\Sigma+\lambda m\bar A).
\end{align*}
For $\lambda>0$, using
\[
 (|x|-s)_+^2\le\frac{C\e^{-m\lambda s}}{(m\lambda)^2}
 (\e^{m\lambda x}+\e^{-m\lambda x})
\]
and \eqref{eq:weighted-mgf} for both signs, we obtain
\[
 \E\sum_i\frac{(|a_i|-s)_+^2}{w_i}
 \le\frac{C\tr\Sigma}{(m\lambda)^2}
       \exp(Cm\lambda^2-m\lambda s).
\]
Take $\lambda=c_1(s+m^{-1/2})$ with $c_1$ sufficiently small.
Then $(m\lambda)^2\gtrsim m$ and
$Cm\lambda^2-m\lambda s\le C-c_0m\delta^2$, which proves
\eqref{eq:weighted}, also when $\delta=0$.

\paragraph{Step 3. Stopping in individual directions.}
Our aim is to keep the accumulated covariance below
$\E Q+2b\Sigma$. We start with $\widehat Q_N=0$.
For $t=N-1,\ldots,J$, let $\Pi_{t+1}$ be the orthogonal
projection onto the negative eigenspaces of
$\widehat Q_{t+1}-\E Q-b\Sigma$ and set
\[
 Y'_t=\Pi_{t+1}Y_t,\qquad
 B'_t=\Pi_{t+1}B_t\Pi_{t+1},\qquad
 \widehat Q_t=\widehat Q_{t+1}+B'_t.
\]
The projection is known before $Y_t$ is revealed. Thus $Y'_t$
is conditionally centered with conditional covariance $B'_t$.

Each update vanishes on the nonnegative eigenspaces of the
current matrix $\widehat Q_{t+1}-\E Q-b\Sigma$. These
eigenspaces remain fixed at all subsequent steps. On the
remaining subspace the current matrix is negative and the
update has operator norm at most $2h\|\Sigma\|_{\op}$.
Consequently, writing $\widehat Q=\widehat Q_J$ and
$D=\widehat Q-\E Q$, we get
\begin{equation}\label{eq:stopping-bound}
 -\Sigma\preceq D\preceq b\Sigma+2h\|\Sigma\|_{\op}I
 \preceq2b\Sigma.
\end{equation}
For the last inequality we take $2h\|\Sigma\|_{\op}
\le b\lambda_{\min}(\Sigma)$. This only restricts the choice
of the sequence $h\downarrow0$ for fixed $\Sigma$.

We now estimate the cost of the discarded components.
Let $P$ be the projection onto the nonnegative eigenspaces
of $\widehat Q-\E Q-b\Sigma$. Each vector in $\ker P$
belongs to the range of every $\Pi_{t+1}$. On this subspace
the quadratic forms of $Q$ and $\widehat Q$ agree. Hence
\begin{align*}
 \tr(Q-\widehat Q)
 &=\tr P(Q-\widehat Q)\\
 &=\tr P(Q-\E Q-b\Sigma)-\tr P(D-b\Sigma)\\
 &\le\tr P(Q-\E Q)-b\tr(\Sigma P).
\end{align*}
Apply \eqref{eq:weighted} with $H=P$ and $\varepsilon=b/4$.
Since $P^2=P$ and $\Sigma^{1/2}P\Sigma^{1/2}\succeq0$, we get
\[
 \E\tr(Q-\widehat Q)
 \le (s+b/4-b)\E\tr(\Sigma P)+C\beta\tr\Sigma
 \le C\beta\tr\Sigma.
\]
By conditional expectation and cyclicity of the trace,
\begin{equation}\label{eq:stopping-cost}
 \begin{aligned}
 \sum_{t\ge J}\E|Y_t-Y'_t|^2
 &=\sum_{t\ge J}\E\tr\big((I-\Pi_{t+1})B_t(I-\Pi_{t+1})\big)\\
 &=\E\tr(Q-\widehat Q)\le C\beta\tr\Sigma.
 \end{aligned}
\end{equation}

We also need \eqref{eq:weighted} for the remaining error $D$.
Let $U,V$ be the block matrices with columns grouped as
$B_t^{1/2}$ and $\Pi_{t+1}B_t^{1/2}$, respectively, for $t\ge J$.
Then $UU^{\mathsf T}=Q$, $VV^{\mathsf T}=\widehat Q$ and
$\|U-V\|_{\HS}^2=\tr(Q-\widehat Q)$. For any symmetric
$H$ with $\|H\|_{\op}\le L_0$, expanding $U=V+(U-V)$ gives
\begin{align*}
 |\tr H(Q-\widehat Q)|
 &\le 2\|HV\|_{\HS}\|U-V\|_{\HS}+L_0\|U-V\|_{\HS}^2\\
 &\le\varepsilon\tr(\Sigma H^2)
      +C_{\varepsilon,L_0}\tr(Q-\widehat Q),
\end{align*}
since $\widehat Q\preceq(1+2b)\Sigma$ by \eqref{eq:stopping-bound}.
As $D=Q-\E Q-(Q-\widehat Q)$, combining this estimate with
\eqref{eq:weighted} and \eqref{eq:stopping-cost} gives
\begin{equation}\label{eq:weighted-D}
 \E\tr(HD)\le s\,\E\tr|\Sigma^{1/2}H\Sigma^{1/2}|
 +2\varepsilon\E\tr(\Sigma H^2)
 +C_{\varepsilon,L_0}\beta\tr\Sigma.
\end{equation}

\paragraph{Step 4. Correcting the conditional covariances.}
We can now distribute the remaining error among the last
$J$ steps. Set
\[
 R_t=\begin{cases}
 B'_t,&t\ge J,\\
 \E B_t-D/J,&t<J.
 \end{cases}
\]
The matrix $D$ is known before these last steps begin, so all
the $R_t$ are predictable. Moreover,
\[
 \sum_tR_t=\widehat Q+\sum_{t<J}\E B_t-D=\sum_t\E B_t .
\]
By \eqref{eq:reserved} and \eqref{eq:stopping-bound},
\begin{equation}\label{eq:last-reference}
 2b\Sigma\preceq JR_t\preceq\tfrac32\Sigma,\qquad t<J.
\end{equation}

Fix one of these steps. We will choose $JB'_t$ in a small
interval about $JR_t$. The choice should also allow us to
realize $B'_t$ by changing $Y_t$ at small Euclidean cost.
For simplicity, write
\[
 B=JB_t+\beta\Sigma,\qquad R=JR_t.
\]
We have added $\beta\Sigma$ to make $B$ positive definite.
The corresponding independent Gaussian noise will cost
$\beta\tr\Sigma$ over all the remaining steps.

Among the matrices $C$ satisfying
\begin{equation}\label{eq:admissible}
 -2s\Sigma\preceq C-R\preceq2s\Sigma,
\end{equation}
choose one minimizing
\begin{equation}\label{eq:bures}
 \tr B+\tr C-2\tr(B^{1/2}CB^{1/2})^{1/2}.
\end{equation}
This is the squared Bures--Wasserstein distance between
covariances \cite{Bures}. We give all the properties of
this expression that we need.

Since $2s=b\delta$, \eqref{eq:last-reference} implies
\begin{equation}\label{eq:admissible-bounds}
 b\Sigma\preceq C\preceq2\Sigma,\qquad
 (1-\delta)R\preceq C\preceq(1+\delta)R .
\end{equation}
The minimizer is unique by strict concavity of the trace
of the positive square root \cite[Theorem~7]{Bures}, and is
predictable: writing $C=R+\Sigma^{1/2}L\Sigma^{1/2}$
with $\|L\|_{\op}\le2s$ makes the admissible set for $L$ fixed
and compact, and the objective continuous in all variables.

Let
\[
 T=B^{1/2}(B^{1/2}CB^{1/2})^{-1/2}B^{1/2},
 \qquad H=T-I .
\]
Direct multiplication gives $TCT=B$. Consequently, the
minimum in \eqref{eq:bures} equals
\[
 \tr B+\tr C-2\tr(TC)=\tr(CH^2).
\]
Our aim is to prove that
\begin{equation}\label{eq:bures-cost}
 \E\tr(CH^2)\le C_\Lambda\beta\tr\Sigma .
\end{equation}
We first record that $H$ is bounded independently of $\beta$.
Indeed, for a unit eigenvector $u$ of $T$ of eigenvalue
$\tau$, we have
\[
 \tau^2=\frac{\langle Bu,u\rangle}{\langle Cu,u\rangle},
 \qquad \frac{\beta}{2}\le\tau^2\le\frac{3}{2b},
\]
by \eqref{eq:admissible-bounds} and
$\beta\Sigma\preceq B\preceq(1/2+\beta)\Sigma$.
Thus $\|H\|_{\op}\le 1+\sqrt{3/(2b)}$ and
$\|T^{-1}\|_{\op}\le\sqrt{2/\beta}$.

The derivative of the Bures--Wasserstein cost with respect to
$C$ in direction $L$ is $\tr((I-T)L)$
\cite{Bures}; it follows directly from
$D\tr(M^{1/2})[L]=\tfrac12\tr(M^{-1/2}L)$.
The first-order condition therefore gives
\begin{equation}\label{eq:budget-dual}
 \tr H(C-R)=\max_{-2s\Sigma\preceq L\preceq2s\Sigma}\tr(HL)
 =2s\tr|\Sigma^{1/2}H\Sigma^{1/2}|.
\end{equation}

On the other hand, $T=I+H$ commutes with $H$. Thus
\begin{align*}
 \tr H(B-C)&=\tr H(TCT-C)
 =\tr C(2H^2+H^3)\\
 &=\tr CH^2+\tr CH^2T
 \ge\tr CH^2\ge b\tr(\Sigma H^2).
\end{align*}
Combining this with \eqref{eq:budget-dual} gives
\[
 \tr CH^2\le
 \tr H(B-R)-2s\tr|\Sigma^{1/2}H\Sigma^{1/2}|.
\]
We now use the decomposition
\[
 B-R=J(B_t-\E B_t)+D+\beta\Sigma.
\]
Apply \eqref{eq:weighted} to the first term and
\eqref{eq:weighted-D} to the second. The two terms containing
$s$ cancel exactly with the negative term above. The last
term costs at most $\beta\|H\|_{\op}\tr\Sigma$. We obtain
\[
 \E\tr CH^2
 \le 3\varepsilon\E\tr(\Sigma H^2)
      +C_{\varepsilon,\Lambda}\beta\tr\Sigma
 \le \frac{3\varepsilon}{b}\E\tr CH^2
      +C_{\varepsilon,\Lambda}\beta\tr\Sigma .
\]
Taking $\varepsilon=b/6$ proves \eqref{eq:bures-cost}.

\paragraph{Step 5. Realizing the covariances and passing to the limit.}
At step $t<J$, reveal a fresh standard Gaussian $G_t$ together
with $Y_t$, independently of the entire original construction
and of all the other added Gaussians. With the matrices chosen
at that step, set
\[
 Y'_t=T^{-1}\left(Y_t+\sqrt{\frac{\beta}{J}}\,
                           \Sigma^{1/2}G_t\right).
\]
This is a martingale difference for the enlarged filtration.
Its conditional covariance is
\[
 B'_t=\frac1J T^{-1}BT^{-1}=\frac CJ .
\]
Thus \eqref{eq:admissible-bounds} gives \eqref{eq:budget}.
Furthermore,
\[
 Y'_t-Y_t=-HY'_t+\sqrt{\frac{\beta}{J}}\,\Sigma^{1/2}G_t.
\]
Taking conditional second moments and then expectations gives
\[
 \E|Y'_t-Y_t|^2
 \le\frac2J\E\tr(CH^2)+\frac{2\beta}{J}\tr\Sigma
 \le\frac{C_\Lambda\beta}{J}\tr\Sigma .
\]
Summing over $t<J$ and using \eqref{eq:stopping-cost} gives
the first estimate in \eqref{eq:cost-goal}. On steps $t\ge J$
we have $|Y'_t|\le |Y_t|$. On the other steps we have
$\|T^{-1}\|_{\op}\le\sqrt{2/\beta}$. Hence
\[
 \sum_t\E|Y'_t|^3
 \le C_\beta\sum_t\E|Y_t|^3+
       \frac C{\sqrt J}\E|\Sigma^{1/2}G|^3=o(1).
\]
Here $m,\delta,\Sigma$ and hence $\beta>0$ are fixed while
$h\downarrow0$.

By orthogonality the second moments of the two sums are
bounded by $2\tr\Sigma$ and
\[
 \E\left|\sum_t(Y_t-Y'_t)\right|^2
 =\sum_t\E|Y_t-Y'_t|^2\le C_\Lambda\beta\tr\Sigma .
\]
Take a joint weak limit $(S_m,Z_{m,\delta})$ along a subsequence.
The first marginal follows from \eqref{eq:starting} and the
representation in Lemma~\ref{lem:increments}. The deterministic
sums of $(1\pm\delta)R_t$ converge to $(1\pm\delta)\Sigma$.
Lemma~\ref{lem:replacement}, applied twice to the same modified
increments, proves \eqref{eq:sandwich}. Lower semicontinuity
of the squared cost proves \eqref{eq:trace-goal}.

\paragraph{Step 6. A single coupling for all directions.}
Write $\alpha=C_\Lambda\beta$ and let $\mathcal C$ be the set
of error matrices $\E[(S_m-Z)\otimes(S_m-Z)]$ of all couplings
satisfying \eqref{eq:sandwich}. It is convex by mixing and
compact: the upper convex order gives a uniform fourth moment
bound on $Z$, and the first marginal is fixed. These facts give
tightness and uniform integrability of the squared error;
the convex orders pass to weak limits as in
Lemma~\ref{lem:replacement}.

For $W\succ0$, apply the trace estimate \eqref{eq:trace-goal}
to the summands $W^{1/2}X_i$ and pull the coupling back by
$W^{-1/2}$. The covariance hypothesis has the same constant
$\Lambda$, so
\[
 \min_{M\in\mathcal C}\tr(WM)\le\alpha\tr(W\Sigma).
\]
By continuity this holds for $W\succeq0$ as well.
If $\mathcal C$ did not meet the closed convex set
$\{M:M\preceq\alpha\Sigma\}$, strict separation would give a
symmetric matrix $W$ with
\[
 \min_{M\in\mathcal C}\tr(WM)>
 \sup_{M\preceq\alpha\Sigma}\tr(WM).
\]
Finiteness of the supremum forces $W\succeq0$, in which case
it equals $\alpha\tr(W\Sigma)$, a contradiction. This proves
\eqref{eq:matrix-coupling}.
\end{proof}

\begin{remark}[Lipschitz images]\label{rem:images}
The same proof applies to the conditionally centered
$b_i(X_i)$ of Lemma~\ref{lem:increments}, with $\Sigma$ their
average covariance, if $\Lip(\Sigma^{-1/2}b_i)\le L$ almost
surely on the input spaces. Here we work in the range of
$\Sigma$ and assume that the conditional input laws have
Poincar\'e constants at most $T$. To see this, replace
$X_i$ by $LX_i$ and $b_i$ by $\Sigma^{-1/2}b_i(\cdot/L)$.
The new maps are contractions, the conditional Poincar\'e
constants are at most $L^2T$, and the averaged output
covariance is $I$. These are exactly the three properties
needed in Steps 1--5. For Step 6, observe that
\[
 (W^{1/2}\Sigma W^{1/2})^{-1/2}W^{1/2}\Sigma^{1/2}
\]
is orthogonal, so the normalized Lipschitz bound is unchanged.
The constants therefore depend only on $L^2T$. For Gaussian
inputs one can take $T=1$ without using KLS.
\end{remark}
\begin{proof}[Proof of Corollary~\ref{thm:main}]
For $1\le v<2$ and $1/\sqrt2\le a\le1$,
the couplings \eqref{eq:upperorder} and
\eqref{eq:lowerorder} follow directly from
Theorem~\ref{thm:two-sided}, taking
$\delta=v-1$ and $\delta=1-a^2$, respectively.

For the remaining Gaussian scales, let
$S^{(1)},\ldots,S^{(r)}$ be independent copies
of $S_m$ and put
\[
 T=\frac1{\sqrt r}\sum_{j=1}^r S^{(j)},
 \qquad S=S^{(1)}.
\]
Applying Theorem~\ref{thm:two-sided} to the
$rm$ summands of $T$, with $\delta=1/2$,
we obtain a coupling $(T,Z)$ such that
\[
 \frac1{\sqrt2}G\preceq_{\rm cx}Z
 \preceq_{\rm cx}\sqrt{\frac32}\,G
\]
and
\[
 \E[(T-Z)\otimes(T-Z)]
 \preceq\frac{C}{rm}\e^{-crm}I.
\]
We realize this coupling by drawing $Z$ conditionally
on $T$, independently of the individual blocks
given $T$. By centering and exchangeability,
\[
 \E[\sqrt rT\mid S]=S,
 \qquad
 \E[S\mid T,Z]=\frac{T}{\sqrt r}.
\]

Set
\[
 \widehat S_m=\sqrt r\,\E[Z\mid S],
 \qquad
 \widetilde S_m=S+\frac{Z-T}{\sqrt r}.
\]
By conditional Jensen's inequality,
\[
 \widehat S_m\preceq_{\rm cx}\sqrt rZ
 \preceq_{\rm cx}\sqrt{\frac{3r}{2}}\,G.
\]
Moreover,
\[
 S-\widehat S_m
 =\sqrt r\,\E[T-Z\mid S],
\]
so conditional Jensen in every direction gives
\[
 \E[(S-\widehat S_m)\otimes(S-\widehat S_m)]
 \preceq\frac Cm\e^{-crm}I.
\]
Taking $r=\lfloor2v/3\rfloor$ for $v\ge2$
proves \eqref{eq:upperorder}.

Similarly, since
\[
 \E[\widetilde S_m\mid T,Z]=\frac Z{\sqrt r},
\]
we have
\[
 \frac1{\sqrt{2r}}G\preceq_{\rm cx}\widetilde S_m,
 \qquad
 \E[(S-\widetilde S_m)\otimes(S-\widetilde S_m)]
 \preceq\frac{C}{r^2m}\e^{-crm}I.
\]
Taking $r=\lfloor1/(2a^2)\rfloor$
for $0<a\le1/\sqrt2$ proves \eqref{eq:lowerorder}.

Taking traces in \eqref{eq:upperorder} and
\eqref{eq:lowerorder} and using the Lipschitz
property of $F$ proves \eqref{eq:upper-param}
and \eqref{eq:lower-param}.

If $\Cov X_i\preceq I$, add independent Gaussian
noise of covariance $I-\Cov X_i$ to each summand.
Applying conditional Jensen to the resulting
coupling proves the upper estimates for the
original sum.

Taking $a$ constant gives \eqref{eq:reverse},
whereas taking
\[
 v=C_1\left(1+\frac{\log(\e n/k)}m\right)
\]
gives \eqref{eq:upper}. For sublinear $F$, divide
\eqref{eq:lower-param} by $a$ and take
\[
 a=c_\eta\left(1+\frac{\log(\e n/k)}m\right)^{-1/2}.
\]
Choosing $c_\eta$ sufficiently small makes the
error at most $\eta L\sqrt k$, proving
\eqref{eq:localized}.

Finally, translating $K$ to contain the origin
gives
\[
 \Lip(h_K)\le\diam K\le\sqrt{2\pi}\,w(K),
\]
by comparison with a diameter segment.
Taking $k=1$ in \eqref{eq:upper} and
\eqref{eq:localized}, and absorbing the lower
comparison error for sufficiently small $\eta$,
proves \eqref{eq:double}.
\end{proof}

\begin{remark}[Norm comparisons]
For a norm on the range of $\Sigma$, let
$g=\E\|G_\Sigma\|$ and $d=\rank\Sigma\ge1$. After whitening,
a supporting linear functional gives
$\Lip(\|\Sigma^{1/2}\cdot\|)\le\sqrt{\pi/2}\,g$.
The theorem thus gives
\[
 \sqrt{1-\delta}-C_\Lambda\sqrt{d/m}\,\e^{-c_\Lambda m\delta^2}
 \le\frac{\E\|S_m\|}{g}
 \le\sqrt{1+\delta}+C_\Lambda\sqrt{d/m}\,\e^{-c_\Lambda m\delta^2}.
\]
Taking $\delta=\varepsilon/2$ gives
\begin{equation}\label{eq:relative-norm}
 m\ge C_\Lambda\varepsilon^{-2}\log(\e d)
 \quad\Longrightarrow\quad
 (1-\varepsilon)g\le\E\|S_m\|\le(1+\varepsilon)g.
\end{equation}
Taking $r=\lceil C_\Lambda\log(\e d)/m\rceil$ independent
blocks, the relative bound at $\varepsilon=1/2$ and
$T/\sqrt r\preceq_{\rm cx}S_m\preceq_{\rm cx}\sqrt r\,T$
therefore give, for every $m\ge1$,
\begin{equation}\label{eq:norm-factor}
 \frac{c_\Lambda g}{\sqrt{1+\log(\e d)/m}}
 \le\E\|S_m\|\le C_\Lambda\sqrt{1+\log(\e d)/m}\,g.
\end{equation}
Whenever the norm satisfies the two-point bound of
Remark~\ref{rem:quadratic} with $A$, one may further replace $\log(\e d)$ in these estimates by
$C\log(\e+\tr(A\Sigma A^{\mathsf T})/g^2)$.
\end{remark}

\begin{remark}[Conditional reverse comparison]\label{thm:conditional}
If $\Cov(X_i\mid\Theta_i)\preceq I$ and $\Sigma\succeq\kappa I$,
$0<\kappa\le1$, the very same block argument, now with
$\Lambda=1/\kappa$ and $r=\lfloor\kappa/(2a^2)\rfloor$, gives
\[
 \E F(aG)\le\E F(S_m)+C_\kappa La^2\sqrt{n/m}\,
                              \e^{-c_\kappa m/a^2},
 \qquad 0<a\le\sqrt{\kappa/2}.
\]
\end{remark}

\begin{remark}[Optimality of the coupling and the parametric scales]
\label{rem:sandwich-sharp}\label{rem:param-sharp}
The same example tests the common coupling and the upper comparison.
Take independent coordinates distributed as $E-1$, with $E$
exponential of mean one. Let $p_m$ be the density of a coordinate
of $S_m$ and $\varphi_v$ the $N(0,v)$ density. For $v\ge1$
and $s>0$, the gamma density, Stirling's bound and
$\log(1+s)\ge2s/(2+s)$ give
\[
 \log\frac{p_m(\sqrt m\,s)}{\varphi_v(\sqrt m\,s)}
 \ge -\frac1{12m}-s+ms^2\left(\frac1{2v}-\frac1{2+s}\right).
\]
For $\sqrt m\,s\ge b:=64(1+(v-1)\sqrt m)$, the last term is
at least $4s$, since $s-2(v-1)\ge s/2$, $v\le\sqrt m\,s/32$
and $2+s\le2\sqrt m\,s$. Thus the log ratio exceeds $1/\sqrt m$.
For the convex $1$-Lipschitz test $F(x)=n^{-1/2}\sum_i(x_i-b)_+$,
integration over $[b+\sqrt v,b+2\sqrt v]$ yields
\[
 \E F(S_m)-\E F(\sqrt vG)
 \ge c\sqrt{nv/m}\,\e^{-Cm(v-1)^2/v}.
\]
Indeed $p_m(x)\ge(1+1/\sqrt m)\varphi_v(x)$ throughout
$[b,\infty)$, and
\[
 \int_{b+\sqrt v}^{b+2\sqrt v}(x-b)\varphi_v(x)\,dx
 \ge c\sqrt v\,\e^{-C b^2/v},\qquad
 b^2/v\le C(1+m(v-1)^2/v).
\]
This gives the scale $mv$ for $v\ge3$. For $v=1+\delta$ and
$Z\preceq_{\rm cx}\sqrt vG$, the left side is at most
$\E|S_m-Z|$ under any coupling. Squaring gives
$\E|S_m-Z|^2\ge c(n/m)\e^{-Cm\delta^2}$.

For the reverse comparison take independent uniform coordinates
on $[-\sqrt3,\sqrt3]$. The same test with $b=\sqrt{3m}$ vanishes
on $S_m$, whereas $\E F(aG)\ge ca\sqrt n\,\e^{-Cm/a^2}$ for
$0<a\le1$, by integration over $[b+a,b+2a]$. This proves
optimality of the exponential scales.

\end{remark}
\section{Fisher information and geometric applications}
\label{sec:fisher-applications}
\subsection{A regular convex-order minorant}

We first show that every isotropic log-concave measure
admits a convex-order minorant with uniformly bounded
Fisher information matrix.

\begin{theorem}[A regular convex-order minorant]
\label{thm:fisher}
Let $X$ be isotropic log-concave in $\R^n$.
There exists a centered log-concave random vector
$Z$ with density $p$ such that
\begin{equation}\label{eq:fisher}
 Z\preceq_{\rm cx}X,\qquad
 \mathcal I(Z):=
 4\int_{\R^n}\nabla\sqrt p\otimes\nabla\sqrt p
 \preceq CI.
\end{equation}
In particular, if $X$ is supported on a closed convex
set $K$, then $Z\in K$ almost surely.
\end{theorem}

\begin{proof}
Let $T=C_P(X)$, set
\[
 r^2=\frac{2T}{1+2T},
 \qquad
 Z=(1-r)\sum_{i\ge1}r^{i-1}X_i,
\]
where the $X_i$ are independent copies of $X$.
The series converges in $L_2$, its law is log-concave,
and, since the coefficients sum to one, Jensen's
inequality gives $Z\preceq_{\rm cx}X$.

We shall prove that, for every smooth Lipschitz
function $\phi$,
\begin{equation}\label{eq:fisher-dual}
 |\E\nabla\phi(Z)|^2
 \le B\Var\phi(Z),
 \qquad B=2\frac{1+r}{1-r}.
\end{equation}

The main observation is that the geometric choice
of the coefficients gives
\[
 Z\stackrel d=(1-r)X+rZ',
\]
where $Z'$ is an independent copy of $Z$.

Let $b\ge0$ be the smallest constant such that
\begin{equation}\label{eq:fisher-aux}
 |\E\nabla\phi(Z)|^2
 \le B\Var\phi(Z)+b\Lip(\phi)^2
\end{equation}
for every smooth Lipschitz function $\phi$.
Clearly $b\le1$. We will show that $b\le r^2b$,
which implies that $b=0$.

To this end, put
\[
 g(x)=\E_{Z'}\phi((1-r)x+rZ').
\]
Writing $v=\E\nabla g(X)$, isotropy and the
Poincar\'e inequality give
\begin{align*}
 |v|^2
 &\le2\Var g(X)
   +2\Var(g(X)-\langle v,X\rangle)\\
 &\le2\Var g(X)
   +2T\E|\nabla g(X)-v|^2\\
 &=2\Var g(X)
   +2T\big(\E|\nabla g(X)|^2-|v|^2\big).
\end{align*}
By the choice of $r$, this implies
\[
 |\E\nabla g(X)|^2
 \le r^2\E|\nabla g(X)|^2
      +2(1-r^2)\Var g(X).
\]

For each $x\in\R^n$, write
\[
 \phi_x(z)=\phi((1-r)x+rz).
\]
Since
\[
 \nabla g(x)
 =\frac{1-r}{r}\E_{Z'}\nabla\phi_x(Z'),
\]
dividing the preceding inequality by $(1-r)^2$
gives
\[
 |\E\nabla\phi(Z)|^2
 \le\E_X\left|\E_{Z'}\nabla\phi_X(Z')\right|^2
      +B\Var g(X).
\]

We now apply \eqref{eq:fisher-aux} to $\phi_x$.
Using $\Lip(\phi_x)\le r\Lip(\phi)$ and the
total variance identity, we obtain
\begin{align*}
 |\E\nabla\phi(Z)|^2
 &\le B\E_X\Var_{Z'}\phi_X(Z')
      +B\Var g(X)+br^2\Lip(\phi)^2\\
 &=B\Var\phi(Z)+br^2\Lip(\phi)^2.
\end{align*}
The minimality of $b$ therefore gives $b\le r^2b$.
Since $r<1$, we have $b=0$, proving
\eqref{eq:fisher-dual}.

It remains to pass from \eqref{eq:fisher-dual}
to the Fisher information matrix.
For every $u\in\R^n$, we have
\[
 \left|\int\partial_u\phi\,p\right|^2
 \le B|u|^2\int\phi^2p.
\]
By $L_2(p)$ duality, the distributional derivative
of $p$ can be written as $\partial_up=g_up$, where
\[
 \int g_u^2p\le B|u|^2.
\]
Applying the Sobolev chain rule to
$\sqrt{p+\varepsilon}-\sqrt{\varepsilon}$
and letting $\varepsilon\downarrow0$, we obtain
\[
 4\int|\partial_u\sqrt p|^2
 \le\int g_u^2p\le B|u|^2.
\]
Consequently,
\[
 \mathcal I(Z)\preceq BI
 =2\frac{1+r}{1-r}I\preceq CTI.
\]
Since $T$ is bounded by KLS, this proves
\eqref{eq:fisher}. The assertion about the support
follows directly from the construction of $Z$.
\end{proof}

\begin{remark}
The dependence on the Poincar\'e constant can be
made more precise. Using
\[
 (a+b)^2\le(1+\varepsilon)a^2+
             (1+\varepsilon^{-1})b^2
\]
in the preceding proof and choosing
\[
 r^2=\frac{(1+\varepsilon^{-1})T}
           {1+(1+\varepsilon^{-1})T},
\]
we obtain, for every $0<\varepsilon\le1$,
\[
 \mathcal I(Z)
 \preceq(1+\varepsilon)\frac{1+r}{1-r}I.
\]
On the other hand, independence gives
\[
 \Cov(Z)=\frac{1-r}{1+r}I.
\]
Thus, by the Cram\'er--Rao inequality,
\[
 (\Cov Z)^{-1}
 \preceq\mathcal I(Z)
 \preceq(1+\varepsilon)(\Cov Z)^{-1},
 \qquad
 \Cov(Z)\succeq\frac{c\varepsilon}{T}I.
\]
In particular, the minorant can be chosen arbitrarily
close to equality in the Cram\'er--Rao inequality,
with explicit control of its covariance.
\end{remark}

\subsection{Information capacity}

Smirnov and Vershynin \cite{SV} introduced the
information capacity of a convex body $K$,
\[
 I(K)=\inf_p\|\mathcal I(p)\|_{\rm op}^{1/2},
\]
where the infimum is taken over smooth probability
densities supported in the interior of $K$.
Their work relates this quantity to the problem of
keeping random walks inside convex bodies.

Theorem~\ref{thm:fisher} gives a dimension-free
estimate for the information capacity of every
isotropic convex body. More generally, we have
the following result.

\begin{theorem}[Information capacity]
\label{thm:capacity}
Let $X$ be isotropic log-concave and let $K$ be
a convex body containing the origin in its interior.
Then
\begin{equation}\label{eq:capacity}
 I(K)\le C\E\|X\|_K.
\end{equation}
In particular, if $K$ is isotropic, then
\[
 c\le I(K)\le C.
\]
No symmetry assumption is required.
\end{theorem}

\begin{proof}
Let $Z$ and $p$ be as in Theorem~\ref{thm:fisher}
and put $J=\E\|X\|_K$. By convex order,
\[
 \E\|Z\|_K\le J.
\]
Moreover, the one-dimensional moment comparison
for isotropic log-concave measures gives
\[
 J=\E h_{K^\circ}(X)
 \ge c\max_{u\in K^\circ}|u|.
\]
Indeed, for every $u\in K^\circ$,
\[
 h_{K^\circ}(X)\ge\langle X,u\rangle_+,
 \qquad
 \E\langle X,u\rangle_+
 =\frac12\E|\langle X,u\rangle|\ge c|u|.
\]
Consequently,
\[
 \Lip(\|\cdot\|_K)\le CJ.
\]

Our aim is to construct a density supported on a
numerical dilation of $JK$, without substantially
increasing the Fisher information. Set
\[
 \psi(x)=\left(1-\frac{\|x\|_K}{4J}\right)_+
             \sqrt{p(x)}.
\]
By Markov's inequality,
\[
 \Pp(\|Z\|_K\le2J)\ge\frac12,
 \qquad
 \int\psi^2\ge\frac18.
\]
Furthermore, for every unit vector $u$, the
product rule and \eqref{eq:fisher} give
\begin{align*}
 \int|\partial_u\psi|^2
 &\le2\int|\partial_u\sqrt p|^2
   +\frac{\Lip(\|\cdot\|_K)^2}{8J^2}
       \int p\\
 &\le C.
\end{align*}
Therefore the probability density
\[
 q=\frac{\psi^2}{\int\psi^2}
\]
is supported on $4JK$ and satisfies
\[
 \mathcal I(q)\preceq CI.
\]
Rescaling gives a probability density supported
on $\frac12K$ with Fisher information matrix
bounded above by $CJ^2I$.

Finally, convolution with a sufficiently small
smooth compactly supported probability density
gives a smooth density supported in $\operatorname{int}K$.
Fisher information does not increase under
convolution, by conditional Jensen applied to
the score. This proves \eqref{eq:capacity}.

If $K$ is isotropic, take $X=X_K$. Then
\[
 \E\|X_K\|_K=\frac{n}{n+1}\le1,
\]
and hence $I(K)\le C$.

For the converse, observe that every admissible
density $p$ satisfies
\[
 \|\mathcal I(p)\|_{\rm op}
 \ge\frac4n\int|\nabla\sqrt p|^2
 \ge\frac4n\lambda_1(K)
 \gtrsim |K|^{-2/n},
\]
where the last inequality follows from the
Faber--Krahn inequality. Since $K$ is isotropic,
Gaussian maximum entropy gives $|K|^{1/n}\le C$.
Thus $I(K)\ge c$.
\end{proof}
\subsection{Vector balancing}

Combining Theorem~\ref{thm:capacity} with the results
of Smirnov--Vershynin \cite{SV} and Guo--Fang--Lu
\cite{GFL}, we obtain the following vector balancing
statements.

\begin{theorem}[Vector balancing]
\label{thm:balancing}
Let $X$ be isotropic log-concave in $\R^n$, let $K$
be a symmetric convex body, and put $J=\E\|X\|_K$.

\begin{enumerate}
\item For every family $v_1,\ldots,v_N\in B_2^n$,
there exist signs $\varepsilon_1,\ldots,\varepsilon_N$
such that
\[
 \left\|\sum_{j=1}^N\varepsilon_jv_j\right\|_K
 \le CJ.
\]

\item Let $v_1,\ldots,v_N\in\R^n$ and let
$\varepsilon_1,\ldots,\varepsilon_N$ be independent
Rademacher variables. For every $t\ge1$, there is
an online algorithm which discards some of the steps
$\varepsilon_jv_j$ so that
\[
 \max_{1\le k\le N}
 \left\|\sum_{\substack{j\le k\\j\ {\rm accepted}}}
       \varepsilon_jv_j\right\|_K
 \le CtJ
\]
and
\[
 \E\#\{\text{discarded steps}\}
 \le\frac Ct\sum_{j=1}^N|v_j|.
\]
\end{enumerate}

In particular, if $K$ is isotropic, then one may
replace $J$ by $1$ in both statements.
\end{theorem}

\begin{proof}
By Theorem~\ref{thm:capacity}, there exists a smooth
probability density $p$ supported in the interior
of $K$ such that
\[
 \mathcal I(p)\preceq CJ^2I.
\]
For every $u\in\R^n$, Cauchy--Schwarz gives
\[
 \int|\partial_up|
 =2\int\sqrt p\,|\partial_u\sqrt p|
 \le\sqrt{\langle\mathcal I(p)u,u\rangle}
 \le CJ|u|.
\]
By dilating the corresponding measure, we obtain
a probability density supported in the interior
of $CJK$ with directional total variation at most
$1/3$ in every unit direction. The first assertion
now follows from \cite[Corollary~2.3]{GFL}.

Similarly, the dilated body $tJK$ supports a smooth
probability density with Fisher information matrix
bounded above by $Ct^{-2}I$. Applying
\cite[Theorem~1.1]{SV} proves the second assertion.

Finally, when $K$ is isotropic, take $X=X_K$ and
use $\E\|X_K\|_K=n/(n+1)$.
\end{proof}

Taking $K=\sqrt3 B_\infty^n$, the isotropic cube,
we recover the dimension-free Koml\'os bound of
Guo--Fang--Lu \cite{GFL}. The theorem extends the
same order of discrepancy to every symmetric
isotropic convex body.

\subsection{Projections and sections of convex bodies}

A difficulty in extending results from symmetric to
non-symmetric convex bodies is that the projections of
a centered convex body need not themselves be centered.
This problem was studied by Vritsiou \cite{Vritsiou}
in connection with the existence of regular $M$-ellipsoids
for non-symmetric convex bodies and with the
Blaschke--Santal\'o-type inequality
\[
 \vr(P_EK)\vr(K^\circ\cap E)\le C\frac nk.
\]
Writing
\[
 K_{\rm in}=K\cap(-K),\qquad
 K_{\rm out}=\operatorname{conv}(K,-K),
\]
Vritsiou \cite[Corollary~11]{Vritsiou} proved that
\[
 \left(\frac{|P_EK_{\rm out}|}{|P_EK_{\rm in}|}\right)^{1/k}
 \le C\left(\frac nk\right)^5
          \log^2(\e n/k).
\]
More recently, Tziotziou \cite{Tziotziou}, using the
estimates for $M$ and $M^*$ in isotropic position,
obtained the bound $C(n/k)\log^3(\e n)$ for both
projections and sections.

Our aim is to remove the logarithmic factor and obtain
the optimal order $n/k$. To this end, we first establish
a more general inequality for individual projections,
using Theorem~\ref{thm:fisher}.

\begin{theorem}[Individual projections]
\label{prop:individual}
Let $X$ be isotropic log-concave in $\R^n$ and
let $A$ be a convex body. For every $E\in G_{n,k}$,
\begin{equation}\label{eq:individual-projections}
 |P_EA|^{1/k}\le\frac Ck\E h_A(X).
\end{equation}
In particular, if $K$ is isotropic, then
\[
 |P_EK^\circ|^{1/k}\le\frac Ck
 \qquad(E\in G_{n,k}).
\]
\end{theorem}

\begin{proof}
Let $Z$ be given by Theorem~\ref{thm:fisher} and put
$J=\E h_A(X)$. Then
\[
 \E h_A(Z)\le J,\qquad \mathcal I(Z)\preceq CI.
\]
Since $X$ and $Z$ are centered, we may translate $A$
so that $0\in\operatorname{int}A$ and the Santal\'o
point of $P_EA$ is the origin.

Write $U=P_EZ$ and $V=P_{E^\perp}Z$, and let $p_v$
denote the conditional density of $U$ given $V=v$.
By the definition of the Fisher information matrix,
\[
 \E\tr\mathcal I(p_V)
 =\tr(P_E\mathcal I(Z))\le Ck.
\]
Stam's entropy--Fisher information inequality
\cite{Stam}, followed by Jensen's inequality, gives
\begin{align*}
 h(U\mid V)
 &\ge\frac k2\E\log
       \frac{2\pi\e k}{\tr\mathcal I(p_V)}\\
 &\ge-Ck,
\end{align*}
where $h(U\mid V)$ denotes conditional
differential entropy.

Fix $t>0$ and set
\[
 g(v)=\int_E\e^{-th_A(u+v)}\,du.
\]
By the non-negativity of the relative entropy of
$p_v$ with respect to the density proportional to
$\e^{-th_A(u+v)}$ on $E$, we have
\[
 h(U\mid V)\le t\E h_A(Z)+\E\log g(V).
\]
By Pr\'ekopa's theorem, $g$ is log-concave.
Since $\E V=0$, Jensen's inequality therefore gives
\[
 -Ck\le tJ+\log g(0).
\]
On the other hand,
\[
 g(0)=\int_E\e^{-th_A(u)}\,du
     =\frac{k!}{t^k}|(P_EA)^{\circ,E}|,
\]
where the polar is taken in $E$.

Choosing $t=k/J$, we obtain
\[
 |(P_EA)^{\circ,E}|^{1/k}\ge\frac cJ.
\]
The Blaschke--Santal\'o inequality now yields
\[
 |P_EA|^{1/k}
 \le\frac{|B_2^k|^{2/k}}
          {|(P_EA)^{\circ,E}|^{1/k}}
 \le\frac{CJ}{k}.
\]
This proves \eqref{eq:individual-projections}.

For the last assertion, take $X=X_K$ and
$A=K^\circ$, and use
\[
 \E h_{K^\circ}(X_K)=\E\|X_K\|_K\le1.
\]
\end{proof}
For a convex body $K$ containing the origin in its
interior, write
\[
 K_{\rm in}=K\cap(-K),\qquad
 K_{\rm out}=\operatorname{conv}(K\cup(-K)).
\]
The preceding theorem gives sharp estimates for
the ratios of corresponding projections and sections
of these two symmetric bodies.

\begin{theorem}[Inner and outer symmetrizations]
\label{thm:innerouter}
Let $K$ be a convex body in $\R^n$ such that either
$K$ or $K^\circ$ is centered. For every $E\in G_{n,k}$,
\begin{equation}\label{eq:innerouter}
 \max\left\{
 \left(\frac{|P_EK_{\rm out}|}{|P_EK_{\rm in}|}\right)^{1/k},
 \left(\frac{|K_{\rm out}\cap E|}{|K_{\rm in}\cap E|}\right)^{1/k}
 \right\}
 \le C\frac nk.
\end{equation}
The order $n/k$ is optimal.

In particular, if $K$ is isotropic, then
\[
 c\le |K_{\rm in}\cap E|^{1/k}
 \le |P_EK_{\rm in}|^{1/k}
 \le |P_EK_{\rm out}|^{1/k}
 \le C\frac nk.
\]
\end{theorem}

\begin{proof}
Assume first that $K$ is centered. By affine invariance,
we may put $K$ in isotropic position.

Let $f_E$ denote the density of $P_EX_K$. By isotropy
and Markov's inequality, $\|f_E\|_\infty\ge c^k$.
Thus, by the Rogers--Shephard inequality \cite{RSprojection},
\[
 |P_EK|\|f_E\|_\infty\le\binom nk,
\]
and consequently
\[
 |P_EK|^{1/k}\le C\frac nk.
\]
On the other hand, Theorem~\ref{prop:individual} gives
\[
 |P_EK^\circ|^{1/k}
 \le\frac Ck\E\|X_K\|_K\le\frac Ck.
\]

Since $K_{\rm out}\subset K-K$, the difference-body
inequality of Rogers--Shephard yields
\[
 |P_EK_{\rm out}|^{1/k}\le C\frac nk,
 \qquad
 |P_E(K^\circ)_{\rm out}|^{1/k}\le\frac Ck.
\]
Using
\[
 (K_{\rm in}\cap E)^{\circ,E}
 =P_E(K^\circ)_{\rm out},
\]
the reverse Santal\'o inequality gives
\[
 |K_{\rm in}\cap E|^{1/k}\ge c.
\]

Combining these estimates, we obtain
\[
 \max\left\{
 \frac{|P_EK_{\rm out}|}{|P_EK_{\rm in}|},
 \frac{|K_{\rm out}\cap E|}{|K_{\rm in}\cap E|}
 \right\}^{1/k}
 \le C\frac nk.
\]
If $K^\circ$ is centered, apply the preceding
argument to $K^\circ$ and use the identities
\[
 (K^\circ)_{\rm in}=(K_{\rm out})^\circ,
 \qquad
 (K^\circ)_{\rm out}=(K_{\rm in})^\circ.
\]
The symmetric volume-product inequalities,
together with duality between projections
and sections, give the desired estimates for $K$.
\end{proof}
\noindent In order to see that the order $n/k$ is optimal,
consider the simplex
\[
 K=\left\{x\in\R^n:x_i\ge-1,\
                         \sum_{i=1}^n x_i\le1\right\}.
\]
We have
\[
 K_{\rm in}\subset B_\infty^n,\qquad
 K_{\rm out}\supset\frac{n+1}{2}B_1^n.
\]
For a coordinate subspace $E$ of dimension $k$,
both ratios in \eqref{eq:innerouter} are therefore
bounded below by
\[
 \frac{n+1}{2(k!)^{1/k}}\gtrsim\frac nk.
\]
As a further consequence of Theorem~\ref{thm:innerouter},
we recover the sharp volume-product estimate of
Vritsiou \cite[Theorem~4]{Vritsiou}.
Indeed, since
\[
 P_EK\subseteq P_EK_{\rm out},
 \qquad
 K^\circ\cap E\subseteq(P_EK_{\rm in})^{\circ,E},
\]
the symmetric Santal\'o inequality gives
\begin{align*}
 \vr(P_EK)\vr(K^\circ\cap E)
 &\le
 \vr(P_EK_{\rm out})
 \vr((P_EK_{\rm in})^{\circ,E})\\
 &\le
 \frac{\vr(P_EK_{\rm out})}{\vr(P_EK_{\rm in})}
 \le C\frac nk.
\end{align*}

\subsection{Reverse Faber--Krahn in prescribed positions}

The affine reverse Faber--Krahn problem was recently
solved by Colbrook and Stepaniants \cite{CSspectral}.
The matrix estimate \eqref{eq:fisher} provides a
direct approach to this problem in prescribed positions,
and yields corresponding estimates for all central
sections.

\begin{theorem}[Dirichlet energy of convex bodies and
their sections]\label{thm:dirichlet}
Let $X$ be a centered log-concave random vector
supported on a convex body $K$, with covariance
$\Sigma\succ0$. There exists a nonnegative function
$\psi\in H^1_0(\operatorname{int}K)$ satisfying
\begin{equation}\label{eq:energy-test}
 \int_K\psi^2=1,\qquad
 \int_K x\psi^2(x)\,dx=0,\qquad
 \int_K\nabla\psi\otimes\nabla\psi
 \preceq C\Sigma^{-1}.
\end{equation}
In particular, for every $E\in G_{n,k}$,
\begin{equation}\label{eq:dirichlet-sections}
 \lambda_1(K\cap E)
 \le C\tr(P_E\Sigma^{-1}).
\end{equation}
Consequently, if $K$ is isotropic, then
\[
 \lambda_1(K\cap E)\le Ck,
 \qquad E\in G_{n,k}.
\]
\end{theorem}

\begin{proof}
Applying Theorem~\ref{thm:fisher} to
$\Sigma^{-1/2}X$ and transforming back, we obtain
a centered random vector $Z$ with density $p$ such that
\[
 Z\preceq_{\rm cx}X,\qquad
 \mathcal I(Z)\preceq C\Sigma^{-1}.
\]
Since $X$ is supported on $K$, so is $Z$. Thus $\psi=\sqrt p$
vanishes almost everywhere outside $K$ and
\[
 \int\nabla\psi\otimes\nabla\psi
 =\tfrac14\mathcal I(Z)\preceq C\Sigma^{-1}.
\]
To see directly that $\psi\in H^1_0(\operatorname{int}K)$,
note that $0\in\operatorname{int}K$ by centering and
non-degeneracy. For $0<s<1$, $\psi(\cdot/s)$ is supported
on $sK\subset\operatorname{int}K$ and converges to $\psi$
in $H^1$ as $s\uparrow1$. These dilates can be mollified
inside $K$. This proves \eqref{eq:energy-test}.

We now use $\psi$ to estimate the first Dirichlet
eigenvalue of every central section of $K$.
For $v\in P_{E^\perp}K$, set
\[
 K_v=\{u\in E:u+v\in K\}.
\]
By Sobolev slicing and the variational characterization
of $\lambda_1$, for almost every $v$,
\[
 \lambda_1(K_v)\int_{K_v}\psi(u+v)^2\,du
 \le\int_{K_v}|P_E\nabla\psi(u+v)|^2\,du.
\]
Integrating over $v$ gives
\[
 \int_K\lambda_1(K_{P_{E^\perp}x})\psi(x)^2\,dx
 \le\int_K|P_E\nabla\psi(x)|^2\,dx
 \le C\tr(P_E\Sigma^{-1}).
\]

On the other hand, convexity of $K$ gives
\[
 (1-t)K_v+tK_w\subseteq K_{(1-t)v+tw}.
\]
Hence, by the Brunn--Minkowski inequality for the
first Dirichlet eigenvalue \cite{BL}, the function
$v\mapsto\lambda_1(K_v)^{-1/2}$ is concave.
In particular, $v\mapsto\lambda_1(K_v)$ is convex.

Indeed $s\mapsto s^{-2}$ is convex and decreasing on
$(0,\infty)$. We apply this observation on the interior of
$P_{E^\perp}K$, where the fibers have nonempty relative
interior. Since $\int_K x\psi(x)^2\,dx=0$, Jensen's inequality
yields
\[
 \lambda_1(K\cap E)
 \le\int_K\lambda_1(K_{P_{E^\perp}x})\psi(x)^2\,dx
 \le C\tr(P_E\Sigma^{-1}).
\]
The isotropic case follows by taking $X=X_K$.
\end{proof}

\begin{remark}
The order $k$ in \eqref{eq:dirichlet-sections} is
optimal, as shown by the coordinate sections of
the isotropic cube $[-\sqrt3,\sqrt3]^n$.

Taking $E=\R^n$, we obtain $\lambda_1(K)\le Cn$
for every isotropic convex body. Since
$|K|^{1/n}\le C$ in this normalization, it follows
that
\[
 \lambda_1(K)|K|^{2/n}\le Cn.
\]
Thus we recover the affine reverse Faber--Krahn
inequality, without any symmetry assumption.

Moreover, let $K$ be an origin-symmetric convex body
of volume one in maximal Gaussian measure position.
By \cite[Proposition~2.1]{CSspectral}, the normalized
restriction of the Gaussian measure to $K$ satisfies
\[
 \Cov(\gamma_K)=\alpha I,\qquad c\le\alpha\le1.
\]
Applying Theorem~\ref{thm:dirichlet} to this measure
gives
\[
 \lambda_1(K\cap E)\le Ck,
 \qquad E\in G_{n,k}.
\]
This last assertion does not require KLS, since
$\alpha^{-1/2}X$, with $X\sim\gamma_K$, has bounded
Poincar\'e constant by Brascamp--Lieb and the lower
bound on $\alpha$.
\end{remark}
\section{A general covering theorem}

We shall now apply the main comparison
to obtain Euclidean covering estimates. The formulation
below does not require the body or the auxiliary measure
to be in any particular position.

Write $\omega_k=|B_2^k|$ and use normalized Haar measure on
the Grassmannian. Our normalization for mean projection
volumes is
\[
 W_{[k]}(A)=\left(\int_{G_{n,k}}\frac{|P_EA|}{\omega_k}
                                  \,dE\right)^{1/k}.
\]
In particular $W_{[1]}(A)=M^*(A)$ and $W_{[n]}(A)=\vr(A)$.
\begin{theorem}\label{thm:entropy-general}
Let $X$ be a centered log-concave random vector in $\R^n$
with covariance matrix $\Sigma>0$, and let $A$ be a convex
body. Set
\[
 J=\frac{\E h_A(X)}{\sqrt{\lambda_{\min}(\Sigma)}}.
\]
If, in addition, $X$ has density
\[
 f(x)=\frac1Z
 \exp\left(-\frac12\langle Qx,x\rangle\right)
 \mathbf1_K(x),
 \qquad Q\succeq0,
\]
where $K$ is a convex body and
\[
 \eta=1-\|\Sigma^{1/2}Q\Sigma^{1/2}\|_{\op}>0,
\]
then one may take the stronger choice
\begin{equation}\label{eq:J-general}
 J=\min\left\{
 \frac{\E h_A(X)}{\sqrt{\lambda_{\min}(\Sigma)}},
 \frac{\sqrt{\lambda_{\max}(\Sigma)}}{\eta^2}
 \int_{\partial K}h_A(\nu_K(x))f(x)\,
 d\mathcal H^{n-1}(x)
 \right\}.
\end{equation}
For either choice, we have
\[
 \diam A\le CJ,\qquad
 w(A)\le CJ\sqrt{\log(\e n)},
\]
and, for every $t>0$,
\begin{equation}\label{eq:covering-general}
 \log N(A,t\B)\le
 C\begin{cases}
 \displaystyle n\log\left(\frac{\e J}{t\sqrt n}\right),
 &0<t\le J/\sqrt n,\\[3mm]
 \displaystyle\frac{J^2}{t^2}
 \log\left(\e+\frac{nt^2}{J^2}\right),
 &t\ge J/\sqrt n.
 \end{cases}
\end{equation}
Moreover, $N(A,t\B)=1$ whenever $t\ge CJ$.

For every $1\le k\le n$, we also have
\begin{equation}\label{eq:quermass}
 W_{[k]}(A)\le CJ\sqrt{\log(\e n/k)/n},
 \qquad V_k(A)^{1/k}\le C J\frac{\sqrt{\log(\e n/k)}}k ,
\end{equation}
where $V_k$ is the $k$-th intrinsic volume.
All constants are numerical.
\end{theorem}

\begin{proof}
We first work in isotropic coordinates. Our aim is to
estimate the Gaussian width of a convex set $L\subseteq r\B$.
Let $d$ be the dimension of its linear span, and let
$S_m=m^{-1/2}\sum_iX_i$ for independent copies of $X$.

\smallskip
\noindent\emph{The estimate involving the law of $X$.}
The lower half of Theorem~\ref{thm:two-sided}, with
$\delta=1/2$, gives
\[
 w(L)\le C\E h_L(S_m)+Cr\sqrt{d/m}\,\e^{-cm}.
\]
Here $h_L$ is $r$-Lipschitz and depends only on the projection
onto the span of $L$, so the error is controlled by
\eqref{eq:all-linear}. By subadditivity and homogeneity,
\begin{equation}\label{eq:width-comparison}
 w(L)\le C\sqrt m\,\E h_L(X)+Cr\sqrt d\,\e^{-cm}.
\end{equation}

\smallskip
\noindent\emph{The estimate involving the boundary of $K$.}
Suppose now that $X$ has the density in the theorem, so that
$0\preceq Q\preceq(1-\eta)I$ in isotropic coordinates. We
want to replace the expectation in \eqref{eq:width-comparison}
by the boundary integral. For $0\le s\le1$ put
\[
 Y_s=(I-sQ)S_m+(2sI-s^2Q)^{1/2}G,
\]
where $G$ is independent. First smooth $h_L$ by Gaussian convolution, writing
$F(y)=\E h_L(y+\sqrt\varepsilon G')$; in particular,
$\nabla F\in L$. Differentiation and Gaussian integration
by parts give
\begin{equation*}
 \frac d{ds}\E F(Y_s)
 =\E\tr((I-sQ)D^2F(Y_s))
  -\E\langle QS_m,\nabla F(Y_s)\rangle.
\end{equation*}
Since $\nabla f(x)=-Qxf(x)$ in the interior of $K$,
integration by parts in $X_1$ gives
\begin{align*}
 \E\tr((I-sQ)D^2F(Y_s))
 &=\sqrt m\int_{\partial K}
       \E[\langle\nabla F(Y_s),\nu_K(x)\rangle\mid X_1=x]
                      f(x)\,dS(x)\\
 &\quad+\sqrt m\,\E\langle QX_1,\nabla F(Y_s)\rangle\\
 &\le\sqrt m\int_{\partial K} h_L(\nu_K(x))f(x)\,dS(x)
     +\E\langle QS_m,\nabla F(Y_s)\rangle .
\end{align*}
In the last line we used $\nabla F\in L$ and exchangeability
of the summands. Thus the two terms involving $QS_m$ cancel.
Integrating from $0$ to $1$, letting $\varepsilon\downarrow0$
and using Jensen and $2I-Q\succeq(1+\eta)I$, we obtain
\[
 \sqrt{1+\eta}\,w(L)\le\E h_L(Y_1)
 \le\E h_L(S_m)+\sqrt m\int_{\partial K}h_L(\nu_K)f\,dS.
\]
This time we apply the upper half of
Theorem~\ref{thm:two-sided}, with $\delta=\eta/2$. It gives
\[
 \E h_L(S_m)\le\sqrt{1+\eta/2}\,w(L)
              +Cr\sqrt{d/m}\,\e^{-cm\eta^2}.
\]
Since $\sqrt{1+\eta}-\sqrt{1+\eta/2}\ge c\eta$, we may
absorb the width term. Taking $m=\lceil k/\eta^2\rceil$
and renaming $k$ as $m$ gives, for every integer $m\ge1$,
\begin{equation}\label{eq:boundary-width-comparison}
 w(L)\le \frac{C\sqrt m}{\eta^2}
 \int_{\partial K} h_L(\nu_K)f\,dS+Cr\sqrt d\,\e^{-cm}.
\end{equation}
For $Q=0$ this is precisely the heat interpolation for
uniform measures. We do not optimize the dependence on
$\eta$, which is bounded below in the main positions below.

\smallskip
\noindent\emph{Diameter, covering numbers and projection volumes.}
Both quantities defining $J$ are monotone and translation
invariant: the first because $\E X=0$, and the second because
$\int_{\partial K}\nu_K f\,dS=-Q\E X=0$. Apply the preceding
estimates to a diameter segment of $A$, translated to have
midpoint zero. Since $d=1$ for this segment, choosing $m$ a
sufficiently large numerical constant gives $\diam A\le CJ$.

More generally, for every $x\in A$, $r>0$ and integer $m\ge1$,
\begin{equation}\label{eq:local-width-J}
 w((A-x)\cap r\B)\le C\sqrt m\,J+Cr\sqrt n\,\e^{-cm}.
\end{equation}
Taking $r=CJ$ and $m=\lceil C\log(\e n)\rceil$ gives the
asserted bound on $w(A)$. For $u\ge1$, take instead
$r=uJ/\sqrt n$ and $m=\lceil C\log(\e u^2)\rceil$. Then
\[
 \sup_{x\in A}w((A-x)\cap (uJ/\sqrt n)\B)
 \le CJ\sqrt{\log(\e u^2)}.
\]
This is exactly the hypothesis of Paouris--Pathak
\cite[Propositions~3.3 and~3.5]{PP} for the body
$(n/J)(A-x_0)$, where $x_0\in\operatorname{int}A$.
Applying their results and rescaling gives
\eqref{eq:covering-general} and the first estimate in
\eqref{eq:quermass}. The second follows from Kubota's formula,
using $\omega_j=|B_2^j|$:
\[
 V_k(A)^{1/k}
 =\left(\binom nk\frac{\omega_n}{\omega_{n-k}}\right)^{1/k}
 W_{[k]}(A)\le C\frac{\sqrt n}{k}W_{[k]}(A).
\]
One ball suffices at $t\ge CJ$ by the diameter bound.

\smallskip
\noindent\emph{Arbitrary covariance.}
For the first choice of $J$, apply the isotropic result to
$\Sigma^{-1/2}X$ and $\Sigma^{1/2}A$. The expectation of the
support function is unchanged, and the return map to $A$
has norm $\lambda_{\min}(\Sigma)^{-1/2}$.

For the boundary choice, apply it instead to $\Sigma^{-1/2}X$
and $\Sigma^{-1/2}A$. The new potential matrix is
$\Sigma^{1/2}Q\Sigma^{1/2}$. The boundary integral is unchanged:
under a simultaneous linear map $T$, the normal transforms
to $T^{-\mathsf T}\nu/|T^{-\mathsf T}\nu|$, and the weighted
surface element acquires the factor $|T^{-\mathsf T}\nu|$,
which cancels by homogeneity of $h_{TA}$.
The return map now has norm $\lambda_{\max}(\Sigma)^{1/2}$.
Covering radii and widths increase by at most the norm of the
return map. The same holds for $W_{[k]}$, since intrinsic
volumes of order $k$ increase by at most the $k$-th power of
that norm, by the monotonicity of intrinsic volumes under
linear contractions \cite[Proposition~1.1]{PaourisPivovarov}. This proves the claimed choices of $J$.
\end{proof}

\begin{remark}
When $0\in\operatorname{int}A$, the bound
\eqref{eq:covering-general} also holds for $N(\B,tA^\circ)$:
choose $x_0=0$ in the application of
\cite[Proposition~3.3]{PP} (or use entropy duality
\cite{AMS}).
\end{remark}

For $A=K$ in isotropic coordinates the divergence theorem
gives
\[
 \int_{\partial K}h_K(\nu_K)f\,dS
 =\int_K\operatorname{div}(xf(x))\,dx
 =\tr(I-Q).
\]
Thus we may take $J=\tr(I-Q)/\eta^2$, and for $Q=0$ we
recover $J=n$ for the uniform law.

\begin{remark}[Further refinements]
If $\Sigma=I$ and $A-A\subseteq T\B$ for a linear map $T$,
the matrix error allows the logarithmic factors in the width
and projection-volume estimates to be capped, up to constants,
by $\log(\e+\tr(TT^{\mathsf T})/w(A)^2)$. In the coarse
covering estimate one can use the minimum of this factor and
$\log(\e+nt^2/J^2)$ instead.
The same interpolation also applies to a centered density
$f=Z^{-1}\e^{-V}\mathbf1_K$ for a smooth convex $V$:
in the boundary choice of $J$ one replaces the integral by
\[
 \E h_A(\nabla V(X)-QX)+\int_{\partial K}h_A(\nu_K)f\,dS,
\]
provided $0\preceq Q\preceq(1-\eta)\Sigma^{-1}$.
\end{remark}

\subsection{Applications to classical positions}
\begin{corollary}[Classical positions]
\label{cor:classical-positions}
Let $K$ be a convex body in $\R^n$ normalized so that
$|K|=|B_2^n|$.

In this corollary isotropic position means that the body
is centered and its uniform probability has scalar covariance.
For the polar positions we allow the corresponding scalar
renormalization. Minimal mean width and minimal surface area
refer to minimization among volume-preserving linear images.

\smallskip
\noindent
{\rm (i) Isotropic and maximal Gaussian measure positions.}
If $K$ is in isotropic position, or if its volume-one
dilate is in Bobkov's maximal Gaussian measure position,
then, for every $t\ge1$,
\begin{equation}\label{eq:classical-covering}
 \max_{A\in\{K,K^\circ\}}
 \left\{
 \log N(A,tB_2^n),\,
 \log N(B_2^n,tA)
 \right\}
 \le C\frac{n\log(1+t)}{t^2}.
\end{equation}
Moreover,
\[
 M(K),\,M^*(K)\le C\sqrt{\log(\e n)},
 \qquad
 M(K)M^*(K)\le C\log(\e n).
\]
These estimates also hold for bodies whose polars
are in the corresponding positions.

\smallskip
\noindent
{\rm (ii) Minimal mean width position.}
If $K$ is symmetric and has minimal mean width, then
\[
 M^*(K)\le C\sqrt{\log(\e n)},\qquad
 M(K)M^*(K)\le C\log(\e n).
\]
In particular, $M(K)\le C\log(\e n)$ and
\[
 \max_{A\in\{K,K^\circ\}}
 \left\{
 \log N(A,B_2^n),\,
 \log N(B_2^n,A)
 \right\}
 \le Cn\log(\e+\log n).
\]

\smallskip
\noindent
{\rm (iii) Minimal surface area position.}
If $K$ is symmetric and has minimal surface area,
then
\[
 M^*(K)\le C\frac{n^{3/2}|K|}{|\partial K|},
 \qquad
 M(K)\le C\frac{|\partial K|}{n|K|}
                  \sqrt{\log(\e n)}.
\]
Consequently,
\[
 M^*(K)\le C\sqrt n,\qquad
 M(K)\le C\sqrt{n\log(\e n)}
\]
and
\[
 M(K)M^*(K)\le C\sqrt{n\log(\e n)}.
\]
Furthermore,
\[
 \max_{A\in\{K,K^\circ\}}
 \left\{
 \log N(A,B_2^n),\,
 \log N(B_2^n,A)
 \right\}
 \le Cn\log(\e n).
\]
\end{corollary}

\begin{proof}

By the dual estimate following Theorem~\ref{thm:entropy-general} it suffices to bound the parameters
for $K$ and $K^\circ$.
\smallskip
\noindent
{\it Isotropic position.}
Let $X$ be uniformly distributed in $K$ and write
$\Cov(X)=\alpha^2 I$.
By the slicing theorem and the volume normalization,
$\alpha\simeq n^{-1/2}$.

For $A=K^\circ$, using
$h_{K^\circ}(X)=\|X\|_K\le1$, we may take
\[
 J=\frac{\E h_{K^\circ}(X)}{\alpha}
 \le\frac1\alpha\le C\sqrt n.
\]
For $A=K$, we use the second choice of $J$
and the divergence theorem to obtain
\[
 J=\frac{\alpha}{|K|}
       \int_{\partial K}h_K(\nu(x))\,dS(x)
   =n\alpha\le C\sqrt n.
\]
The covering estimates now follow from
Theorem~\ref{thm:entropy-general}.
The same theorem gives
\[
 w(K),\,w(K^\circ)\le C\sqrt{n\log(\e n)}.
\]
Since $w(A)=\E|G|M^*(A)$ and
$M(K)=M^*(K^\circ)$, the remaining assertions follow.

These optimal estimates for the mean norm and mean
width were obtained by Bizeul--Klartag and Bizeul
\cite{BK,BizeulMM}.

\smallskip
\noindent
{\it Maximal Gaussian measure position.}
Let $K_0$ be the volume-one dilate of $K$ and let
$X$ have density
\[
 f(x)=\frac{1}{Z}\e^{-|x|^2/2}\mathbf1_{K_0}(x).
\]
By the results of Paouris--Pathak
\cite[Theorem~2.2, Corollary~2.3 and
Proposition~4.13]{PP}, we have
\[
 \E X=0,\qquad \Cov(X)=\alpha^2I,
 \qquad c\le\alpha^2\le1-c.
\]
Since $X\in K_0$, the first choice of $J$ gives
\[
 J=\frac{\E h_{K_0^\circ}(X)}{\alpha}\le C
\]
for $A=K_0^\circ$.

On the other hand, the divergence theorem gives
\[
 \int_{\partial K_0}h_{K_0}(\nu(x))f(x)\,dS(x)
 =n-\E|X|^2=n(1-\alpha^2).
\]
Therefore, the second choice of $J$ gives
\[
 J=\frac{\alpha}{(1-\alpha^2)^2}
       n(1-\alpha^2)\le Cn
\]
for $A=K_0$.

Since $K_0=\vr(K_0)K$ and $\vr(K_0)\simeq\sqrt n$,
rescaling shows that for both $K$ and $K^\circ$
we may take $J\le C\sqrt n$. The conclusions follow
as in the isotropic case.

To justify the assertion about polar positions, let $L$ be
the dilate of $K^\circ$ of volume $\omega_n$ in one of the
two positions just considered. The bound for $L^\circ$
at radius one gives $|L^\circ|\le \e^{Cn}\omega_n$.
The inverse Santal\'o inequality \cite{BM} gives
$|L^\circ|\ge c^n\omega_n$ since $|L|=\omega_n$.
Thus $L^\circ$ is a dilate of $K$ by a factor bounded above
and below by numerical constants. Rescaling the estimates
for $L,L^\circ$ proves the assertion. For radii in a fixed
interval around one the volumetric refinement costs at most
$Cn$ in the covering logarithm.
In particular, we recover the optimal covering
estimates of Paouris--Pathak \cite{PP}.

\smallskip
\noindent
{\it Minimal mean width position.}
By minimality and the estimate in the isotropic position,
\[
 M^*(K)\le C\sqrt{\log(\e n)}.
\]

We recall why the classical $MM^*$ argument works in this
particular position, see \cite{GMR,Pisier}. The function
$t\mapsto\E h_K(\exp(tA)G)$ has a minimum at zero for every
traceless matrix $A$. With $f=\nabla h_K$ defined almost
everywhere, differentiation gives
\[
 \E\langle f(G),AG\rangle=0,\qquad
 \E[f(G)G^{\mathsf T}]=\frac{w(K)}n I.
\]
Indeed the first identity makes the matrix scalar and Euler's
identity gives its trace. Differentiation is justified by
the Lipschitz bound and Gaussian integrability. The projection
of $f$ onto the first Gaussian chaos is therefore
$x\mapsto(w(K)/n)x$. Pisier's Gaussian projection estimate
\cite[Chapter~2]{Pisier} for the normed space with unit ball
$K$ gives
\[
 \frac{w(K)}n\big(\E\|G\|_K^2\big)^{1/2}
 \le C\log(\e n)\big(\E\|f(G)\|_K^2\big)^{1/2}
 \le C\log(\e n),
\]
since $f(G)\in K$. Using $\E\|G\|_K=w(K^\circ)$ and
$(\E|G|)^2\asymp n$, we obtain
\[
 M(K)M^*(K)\le C\log(\e n).
\]
Since $M^*(K)\ge1$ by Urysohn's inequality,
we obtain $M(K)\le C\log(\e n)$.

Taking the standard Gaussian as the auxiliary
log-concave vector, we may choose
\[
 J=w(K)\le C\sqrt{n\log(\e n)}
\]
for $K$, and
\[
 J=w(K^\circ)\le C\sqrt n\log(\e n)
\]
for $K^\circ$. Applying
Theorem~\ref{thm:entropy-general} at $t=1$
gives the claimed covering estimates.

\smallskip
\noindent
{\it Minimal surface area position.}
The estimate
\[
 M^*(K)\le C\frac{n^{3/2}|K|}{|\partial K|}
\]
is due to Markessinis, Paouris and Saroglou
\cite[Theorem~7.1]{MPS}.

To estimate $M(K)$, recall that the surface area
measure is isotropic. Hence, by Cauchy's projection
formula and the Cauchy--Schwarz inequality, for every
$\theta\in S^{n-1}$,
\[
 |P_{\theta^\perp}K|
 =\frac12\int_{\partial K}
          |\langle\theta,\nu(x)\rangle|\,dS(x)
 \le\frac{|\partial K|}{2\sqrt n}.
\]
It follows that the density of every marginal
$\langle X,\theta\rangle$, where $X$ is uniform
in $K$, is bounded by
$|\partial K|/(2\sqrt n|K|)$. Consequently,
\[
 \Cov(X)\succeq
 c\frac{n|K|^2}{|\partial K|^2}I.
\]
Since $\E h_{K^\circ}(X)\le1$, for $A=K^\circ$
we may take
\[
 J\le C\frac{|\partial K|}{\sqrt n|K|}.
\]
The mean width estimate in
Theorem~\ref{thm:entropy-general} now gives
\[
 M(K)=M^*(K^\circ)
 \le C\frac{|\partial K|}{n|K|}
             \sqrt{\log(\e n)}.
\]
Multiplying the two estimates proves the
$MM^*$-bound.

Finally, by the isoperimetric and reverse
isoperimetric inequalities \cite{Ball},
\[
 n\le\frac{|\partial K|}{|K|}\le Cn^{3/2}.
\]
Thus $J\le Cn$ for $K^\circ$, and, taking the
Gaussian as the auxiliary measure, we may also
choose
\[
 J=w(K)\le C\frac{n^2|K|}{|\partial K|}
 \le Cn
\]
for $K$. The covering estimates follow once more
from Theorem~\ref{thm:entropy-general}.
\end{proof}

\begin{remark}[Sharpness at unit scale]
For the volume-one ball $D_n$ and the volume-one examples
$L$ of Markessinis, Paouris and Saroglou
\cite[Theorems~1.1 and~1.3]{MPS}, the quantities
$|L+D_n|^{1/n}$ are bounded below by $cn^{1/8}$ and
$c(\log n)^{1/8}$ in minimal surface area and minimal mean
width position, respectively. If $L$ is covered by $N$
translates of $D_n$, then $L+D_n$ is covered by $N$
translates of $2D_n$. Hence
\[
 \log N(L,D_n)\ge n\log\big(|L+D_n|^{1/n}/2\big).
\]
Rescaling gives the two asserted orders for large $n$.
\end{remark}
\section{Mean widths and covering numbers of centroid bodies}

Let $X$ be an isotropic log-concave random vector in $\R^n$.
Recall that its $L_q$-centroid body is defined by
\[
 h_{Z_q(X)}(u)
 =\big(\E|\langle X,u\rangle|^q\big)^{1/q},
 \qquad u\in\R^n.
\]
We write $Z_q=Z_q(X)$.

\begin{theorem}\label{thm:centroid-bodies}
Let $X$ be isotropic log-concave and $1\le q\le n$. Then
\begin{align}
 M(Z_q)&\le C\left(\frac1{\sqrt q}+\sqrt{\frac{\log(\e n)}n}\right),
 \label{eq:centroid-M}\\
 M^*(Z_q)&\le C\left(\sqrt q+q\sqrt{\frac{\log(\e n)}n}\right).
 \label{eq:centroid-Mstar}
\end{align}
Moreover, for either $D=Z_q^\circ$ or $D=q^{-1}Z_q$,
\begin{equation}\label{eq:centroid-covering}
 \log N\left(D,\frac{t}{\sqrt q}B_2^n\right)
 \le
 \begin{cases}
 Cn\log(C_1/t),&0<t<C_0,\\[2mm]
 \displaystyle C\frac q{t^2}\log\left(\e+\frac{nt^2}q\right),
 &t\ge C_0.
 \end{cases}
\end{equation}
Here $C,C_0,C_1$ are absolute constants, and one ball
suffices for $t\ge C\sqrt q$.
\end{theorem}

\begin{proof}
By replacing $X$ with $(X-X')/\sqrt2$, where $X'$ is an
independent copy of $X$, we may assume that $X$ is symmetric.
Indeed, Jensen's and Minkowski's inequalities give
\[
 \frac1{\sqrt2}Z_q(X)
 \subseteq Z_q\left(\frac{X-X'}{\sqrt2}\right)
 \subseteq\sqrt2 Z_q(X).
\]
The two inclusions also hold after polarity, with the
endpoints interchanged and the factors inverted.

Let $X_1,\ldots,X_m$ be independent copies of $X$ and
$S_m=m^{-1/2}\sum_{i=1}^m X_i$. We first observe that
\begin{equation}\label{eq:centroid-sums}
 \tfrac12\sqrt m\,Z_q(X)
 \subseteq Z_{mq}(S_m)
 \subseteq C\sqrt m\,Z_q(X).
\end{equation}
To see this, fix $u\in S^{n-1}$ and write
$U_i=\langle X_i,u\rangle$ and
$a=(\E|U_1|^q)^{1/q}$. Borell's moment inequality \cite{Borell} gives
\[
 \|U_1\|_j\le C\max\{1,j/q\}\,a,\qquad j\ge1.
\]
Expanding the exponential, terms of order $j\le q$ sum
to at most $\e^{cq}$ by monotonicity of moments. For $j>q$
each term is at most $(cCj)^j/j!\le(cC\e)^j$. Thus for
sufficiently small $c$,
\[
 \E\e^{cq|U_1|/a}\le\e^{Cq}.
\]
By independence,
\[
 \E\exp\left(\frac{cq}{a}\sum_{i=1}^m|U_i|\right)
 \le\e^{Cmq},
\]
and $x^p\le(p/\e)^p\e^x$ for $x\ge0$, with $p=mq$, gives
\[
 \left(\E\left|\sum_i U_i\right|^{mq}\right)^{1/(mq)}
 \le Cma.
\]
For the converse, restricting to the event where all the
$U_i$ are positive and applying the arithmetic--geometric
mean inequality, we obtain
\[
 \E\left|\sum_i U_i\right|^{mq}
 \ge m^{mq}\E\prod_i(U_i)_+^q
 =m^{mq}\left(\frac{a^q}{2}\right)^m.
\]

Taking roots and using $2^{-1/q}\ge1/2$ proves
\eqref{eq:centroid-sums}.

Throughout the proof we shall use
Theorem~\ref{thm:two-sided} with $\delta=1/2$.
In particular, for every positively homogeneous convex
$L$-Lipschitz function $F$,
\begin{equation}\label{eq:centroid-comparison}
 \begin{split}
 \frac1{\sqrt2}\E F(G)
 -CL\sqrt{\frac nm}\e^{-cm}
 &\le\E F(S_m)\\
 &\le\sqrt{\frac32}\E F(G)
 +CL\sqrt{\frac nm}\e^{-cm}.
 \end{split}
\end{equation}

\medskip
\noindent\emph{The mean widths.}
By isotropy and Borell's moment inequality,
\[
 cB_2^n\subseteq Z_q\subseteq CqB_2^n,
\]
so both choices of $D$ are contained in $C\B$.
Take
\[
 m=\left\lceil C_1\left(\frac nq+\log(\e n)\right)\right\rceil,
 \qquad p=mq.
\]
Then $p\ge n$ and $\sqrt{n/m}\,\e^{-cm}\le1$ for sufficiently
large $C_1$. Since $h_D$ is $C$-Lipschitz,
\eqref{eq:centroid-comparison} gives
\begin{equation}\label{eq:centroid-width-comparison}
 \tfrac1{\sqrt2}w(D)-C\le\E h_D(S_m)
 \le\sqrt{3/2}\,w(D)+C.
\end{equation}
Our aim is to show that $w(D)\le C\sqrt m$ in both cases.

We first consider $D=Z_q^\circ$. By \eqref{eq:centroid-sums},
\[
 \E h_D(S_m)
 =\E\|S_m\|_{Z_q}
 \le C\sqrt m\,\E\|S_m\|_{Z_p(S_m)}.
\]
Recall that for every non-degenerate random vector $Y$ with finite $p$-th moment
and every $p\ge n$,
\[
 \E\|Y\|_{Z_p(Y)}\le10.
\]
Indeed, if $T$ is a $1/2$-net of $Z_p^\circ(Y)$ with respect
to its own norm, then we may take $|T|\le5^n$, and
\begin{align*}
 \E\|Y\|_{Z_p(Y)}
 &\le2\E\max_{u\in T}|\langle Y,u\rangle|\\
 &\le2|T|^{1/p}
 \max_{u\in T}(\E|\langle Y,u\rangle|^p)^{1/p}\\
 &\le2\cdot5^{n/p}\le10.
\end{align*}
It follows from \eqref{eq:centroid-width-comparison} that
\[
 w(Z_q^\circ)\le C\sqrt m.
\]

We now consider $D=q^{-1}Z_q$. Let
\[
 Y=S_m+2G,
\]
where $G$ is independent of $S_m$, and write the density
of $Y$ as $f(y)=f(0)\e^{-V(y)}$, with $V(0)=0$.

By symmetry and convexity, $V\ge0$ and $V(x/2)\le V(x)/2$.

Consequently,
\[
 \E\e^{V(Y)/2}=f(0)\int\e^{-V(x)/2}\,dx
 \le f(0)\int\e^{-V(x/2)}\,dx=2^n.
\]
It follows that $\Pp(V(Y)>2n\log2+2t)\le\e^{-t}$ for $t>0$.
Integrating this tail gives
$\|V(Y)\|_{L_p}\le2n\log2+2\Gamma(p+1)^{1/p}\le C(n+p)$.
Applying the tangent inequality at $y$ to $x$ and $-x$ yields
\[
 |\langle x,\nabla V(y)\rangle|
 \le V(x)+\langle y,\nabla V(y)\rangle.
\]

Taking the $L_p$ norm in $x$ with the law of $Y$, we find
\[
 h_{Z_p(Y)}(\nabla V(y))
 \le C(n+p)+\langle y,\nabla V(y)\rangle.
\]
Integrating in $y$ against $f$ and using
$-\int\langle y,\nabla f(y)\rangle\,dy=n$ yields
$\E h_{Z_p(Y)}(\nabla V(Y))\le C(n+p)$.
The integration by parts is justified by a cutoff, since
$\nabla V(Y)=\E[G\mid Y]/2$ has finite second moment.
By Jensen and \eqref{eq:centroid-sums},
$Z_p(Y)\supseteq Z_p(S_m)\supseteq cq\sqrt m\,D$. Hence
\begin{equation}\label{eq:centroid-score}
 \E h_D(\nabla V(Y))
 \le C\frac{p+n}{q\sqrt m}\le C\sqrt m.
\end{equation}

We can now estimate $w(D)$. Differentiating the Gaussian
convolution, we have
\[
 \E[G\mid Y]=2\nabla V(Y).
\]
Since $\nabla h_D(y)\in D$ almost everywhere, Jensen's
inequality and positive homogeneity give
\begin{align*}
 2w(D)
 &\le\E h_D(Y)\\
 &=\E\langle S_m+2G,\nabla h_D(Y)\rangle\\
 &\le\E h_D(S_m)
      +4\E h_D(\nabla V(Y))\\
 &\le\sqrt{3/2}\,w(D)+C\sqrt m,
\end{align*}
where the last inequality follows from
\eqref{eq:centroid-width-comparison} and
\eqref{eq:centroid-score}. Thus,
\[
 w(D)\le C\sqrt m.
\]

We have proved the same bound for both choices of $D$.
Since $w(D)=\E|G|\,M^*(D)$ and $\E|G|\simeq\sqrt n$,
our choice of $m$ gives
\[
 M^*(D)\le C\sqrt{m/n}\le C\left(\frac1{\sqrt q}
                       +\sqrt{\frac{\log(\e n)}n}\right).
\]

\medskip
\noindent\emph{The covering numbers.}
Let $T=\{x_1,\ldots,x_l\}$ be an $r$-separated subset
of $D$, with $l\ge2$, and put
\[
 k=\log|T|,
 \qquad
 m=\left\lceil C_2\left(
 \frac{k}{q}+\log\left(\e+\frac nk\right)
 \right)\right\rceil.
\]
Taking $C_2$ sufficiently large, we have $mq\ge k$ and
\[
 \sqrt{\frac nm}\e^{-cm}\le\varepsilon\sqrt k,
\]
where $\varepsilon>0$ is a sufficiently small numerical
constant.

Our aim is to prove, for both choices of $D$, that
\begin{equation}\label{eq:centroid-packing}
 r\sqrt k\le C\sqrt m.
\end{equation}
In the case of $Z_q^\circ$ it suffices to establish
this estimate for local separated sets.

\smallskip
\noindent
First consider $D=Z_q^\circ$ and suppose that
$T\subseteq D\cap(x+4rB_2^n)$ for some $x\in D$.
Define
\[
 F(y)=\max_{u\in T}|\langle y,u-x\rangle|.
\]
The function $F$ is $4r$-Lipschitz. Moreover,
$u-x\in2Z_q^\circ$ for every $u\in T$, so that
\eqref{eq:centroid-sums} gives
\begin{align*}
 \E F(S_m)
 &\le |T|^{1/(mq)}
 \max_{u\in T}
 \big(\E|\langle S_m,u-x\rangle|^{mq}\big)^{1/(mq)}\\
 &\le C\sqrt m.
\end{align*}
By Sudakov's minoration and the lower estimate in
\eqref{eq:centroid-comparison},
\[
 cr\sqrt k
 \le\E F(G)
 \le C\sqrt m+Cr\sqrt{\frac nm}\e^{-cm}.
\]
Our choice of $m$ allows us to absorb the last term,
proving \eqref{eq:centroid-packing}.

\smallskip
\noindent
To prove the corresponding estimate for $D=q^{-1}Z_q$,
we first establish a simple observation concerning
translates of sets of large measure.

Let $Y,Y'$ be independent copies of a symmetric non-degenerate log-concave random vector with law $\mu$, and let $B$
be a symmetric convex set with $\mu(B)\ge3/4$. We claim
that, for every $p\ge1$ and $0\le a\le1$,
\begin{equation}\label{eq:centroid-translates}
 \mu(x+2B)\ge\frac34\e^{-2ap},
 \qquad x\in\frac a8 Z_p(Y).
\end{equation}

Indeed, put $g(x)=\mu(x+2B)$.
Conditionally on $Y+Y'=z$, the vector $Y-Y'$ has a
symmetric log-concave distribution, since its density
is proportional to
\[
 f\left(\frac{z+y}{2}\right)
 f\left(\frac{z-y}{2}\right),
\]
where $f$ is the density of $Y$. On this fiber, $Y'\in B$
is equivalent to $Y-Y'\in z-2B$. The mass of a translate
of $2B$ under the conditional law is even and log-concave
in the translation by Pr\'ekopa's theorem, and is therefore
maximal at zero. Thus
\[
 \mathbb P(Y-Y'\in2B\mid Y+Y')
 \ge\mathbb P(Y'\in B\mid Y+Y').
\]
Multiplying by $|\langle Y+Y',u\rangle|^p$ and integrating,
we obtain
\begin{align*}
 \frac34\E|\langle Y,u\rangle|^p
 &\le\E|\langle Y+Y',u\rangle|^p
       \mathbf1_{\{Y'\in B\}}\\
 &\le\E|\langle Y+Y',u\rangle|^p
       \mathbf1_{\{Y-Y'\in2B\}}\\
 &\le2^p\E|\langle Y,u\rangle|^p g(Y).
\end{align*}
Here the first inequality follows from Jensen's inequality
and the symmetry of the restriction of $\mu$ to $B$,
while the last follows from
$|s+t|^p\le2^{p-1}(|s|^p+|t|^p)$ and exchangeability.

By Pr\'ekopa's theorem, $g$ is symmetric and log-concave.
Thus the set
\[
 K=\{x:g(x)\ge2^{-p-1}\}
\]
is symmetric and convex. Splitting the last expectation
over $K$ and its complement gives
\[
 \frac34h_{Z_p(Y)}(u)^p
 \le2^p h_K(u)^p+\frac12h_{Z_p(Y)}(u)^p.
\]
It follows that
\[
 h_K(u)\ge2^{-1-2/p}h_{Z_p(Y)}(u)
 \ge\frac18 h_{Z_p(Y)}(u),
\]
and therefore
\[
 g(x)\ge2^{-p-1},\qquad x\in\frac18Z_p(Y).
\]
Since $g(0)\ge3/4$, log-concavity of $g$ now proves
\eqref{eq:centroid-translates}.

\smallskip
\noindent
We return to the separated set
$T\subseteq D=q^{-1}Z_q$, and define
\[
 F(y)=\max_{i\ne j}
 \left|\left\langle y,
 \frac{x_i-x_j}{|x_i-x_j|}\right\rangle\right|.
\]
Since $F$ is $1$-Lipschitz and is the maximum of at most
$2|T|^2$ standard Gaussian linear functionals, we have
\[
 \E F(G)\le C\sqrt k.
\]
The upper estimate in \eqref{eq:centroid-comparison}
and our choice of $m$ give
\[
 \E F(S_m)\le C\sqrt k.
\]
Consequently, taking $C_1$ sufficiently large, the
symmetric convex set
\[
 B=\{y:F(y)\le C_1\sqrt k\}
\]
satisfies $\mathbb P(S_m\in B)\ge3/4$.

We apply \eqref{eq:centroid-translates} with
\[
 Y=S_m,\qquad p=mq,\qquad a=\frac{k}{4mq}.
\]
By \eqref{eq:centroid-sums},
\[
 \frac a8Z_{mq}(S_m)
 \supseteq\frac{k}{64\sqrt m}D.
\]
Hence, for every $i$,
\[
 \mathbb P\left(
 S_m\in\frac{k}{64\sqrt m}x_i+2B
 \right)\ge\frac34\e^{-k/2}.
\]
Since $|T|=\e^k\ge2$, the sum of these probabilities
is greater than one. Therefore, two of the translated
sets must intersect, which means that
\[
 \frac{k}{64\sqrt m}(x_i-x_j)\in4B
\]
for some $i\ne j$.

By the definition of $F$ and the separation of $T$,
\[
 F(x_i-x_j)=|x_i-x_j|\ge r.
\]
It follows that
\[
 \frac{kr}{64\sqrt m}\le4C_1\sqrt k,
\]
which proves \eqref{eq:centroid-packing} also for
$D=q^{-1}Z_q$.
In both cases, \eqref{eq:centroid-packing} and the
definition of $m$ give
\[
 r^2k\le C\left(
 \frac{k}{q}+\log\left(\e+\frac nk\right)
 \right).
\]
For $r\ge C_0/\sqrt q$, with $C_0$ sufficiently large,
we absorb the first term on the right-hand side and obtain
\[
 r^2k\le C\log\left(\e+\frac nk\right).
\]
If $k\le r^{-2}$, the desired bound is immediate.
Otherwise, $n/k\le nr^2$, and hence
\begin{equation}\label{eq:centroid-local-packing}
 k\le\frac C{r^2}\log(\e+nr^2).
\end{equation}

For $D=q^{-1}Z_q$, this estimate holds for every
$r$-separated subset of $D$, and therefore gives
directly
\[
 \log N(D,rB_2^n)\le\frac C{r^2}\log(\e+nr^2).
\]

For $D=Z_q^\circ$, refine a cover at radius $2r$ inside each
ball by a maximal $r$-separated subset of its intersection
with $D$. This subset lies in $D\cap(x+4r\B)$ for any one
of its points $x$. Applying \eqref{eq:centroid-local-packing}
and iterating over dyadic scales as in \cite[Section~3.1]{PP},
we obtain
\[
 \log N(D,r\B)\le C\sum_{j\ge0}\frac1{4^jr^2}
                 \log(\e+4^jnr^2)
 \le\frac C{r^2}\log(\e+nr^2).
\]
Thus, substituting $r=t/\sqrt q$, we obtain, for both
choices of $D$,
\[
 \log N\left(D,\frac t{\sqrt q}B_2^n\right)
 \le C\frac q{t^2}
       \log\left(\e+\frac{nt^2}q\right),
 \qquad t\ge C_0.
\]

In particular, taking $t=C_0$ and using $q\le n$, we get
\[
 N\left(D,\frac{C_0}{\sqrt q}B_2^n\right)\le\e^{Cn}.
\]
The same volumetric refinement as before gives
\[
 \log N\left(D,\frac t{\sqrt q}B_2^n\right)
 \le Cn\log(C_1/t),\qquad 0<t<C_0.
\]
Finally, since $D\subseteq CB_2^n$, one ball suffices
for $t\ge C\sqrt q$.
\end{proof}
By the duality of covering numbers \cite{AMS},
the estimates of Theorem~\ref{thm:centroid-bodies}
apply simultaneously to all four covering numbers
\[
 \begin{gathered}
 N(Z_q,t\sqrt q B_2^n),\qquad
 N(B_2^n,tZ_q/\sqrt q),\\
 N(Z_q^\circ,tB_2^n/\sqrt q),\qquad
 N(B_2^n,t\sqrt q Z_q^\circ),
 \end{gathered}
\]
up to changes in the absolute constants.
\begin{remark}
For either choice of $D$, if $D\subseteq T\B$, the logarithm
in the corresponding mean estimate may be replaced by
$C\log(\e+\tr(TT^{\mathsf T})/w(D)^2)$, using the matrix
error in Remark~\ref{rem:quadratic}.
\end{remark}
\begin{remark}[Optimality]
The estimates of Theorem~\ref{thm:centroid-bodies}
are optimal, up to absolute constants, in the worst case.

Indeed, for a standard Gaussian vector,
$Z_q(G)\simeq\sqrt q B_2^n$. Thus, for both choices of $D$,
\[
 M^*(D)\simeq\frac1{\sqrt q},
 \qquad
 \log N\left(D,\frac t{\sqrt q}B_2^n\right)
 \ge n\log(c/t),\qquad 0<t<c.
\]

If $X$ has independent symmetric exponential coordinates
normalized to have unit variance, then
\[
 h_{Z_q(X)}(u)
 \ge\max_i |u_i|\,(\E|X_i|^q)^{1/q}
 \ge cq\|u\|_\infty.
\]
Consequently, $q^{-1}Z_q(X)\supseteq cB_1^n$.

On the other hand, if $X$ is uniform on the isotropic
cube, then $Z_q(X)\subseteq\sqrt3 B_\infty^n$, and hence
$Z_q^\circ(X)\supseteq cB_1^n$.

Since
\[
 M^*(B_1^n)\simeq\sqrt{\frac{\log(\e n)}n},
\]
these examples show that the second term in
\eqref{eq:centroid-M} and \eqref{eq:centroid-Mstar} is also necessary.

Moreover, the classical estimates for the covering
numbers of $B_1^n$ give
\[
 \log N\left(cB_1^n,\frac t{\sqrt q}B_2^n\right)
 \ge c_1\frac q{t^2}
          \log\left(\e+\frac{nt^2}q\right),
 \qquad 1\le t\le c_2\sqrt q.
\]
Thus the covering estimates are sharp in both regimes,
up to absolute rescaling of the covering radius.
\end{remark}

\subsection{Entropy of the subgaussian moment body}
For the uniform measure of an isotropic convex body $K$, define
\[
 \Psi_2(K)=\operatorname{conv}\bigcup_{q\ge1}\frac{Z_q(\mu_K)}{\sqrt q}.
\]
Its support function is equivalent, up to numerical factors, to the $\psi_2$ norm of the corresponding linear functional, by the usual moment characterization. Boundedness makes this a compact convex body (or equivalently one can take the closed convex hull).
\begin{corollary}[Sharp subgaussian-body entropy]\label{cor:psi2}
For isotropic $K$,
\[
 \log N(\Psi_2(K),t\B)\lesssim
 \begin{cases}
 n\log(C/t),&0<t\le1,\\
 \displaystyle\frac n{t^2}\log(\e+t),&t\ge1 .
 \end{cases}
\]
For $t\ge C\sqrt n$ the covering logarithm vanishes. These orders are attained, up to constants and absolute rescaling of $t$, by isotropic crosspolytopes, on $0<t\le c\sqrt n$.
\end{corollary}
\begin{proof}
We first observe that $Z_n\supseteq
c\operatorname{conv}(K\cup(-K))$.
Indeed, for every $u\in S^{n-1}$, choose $x_0\in K$
at which $|\langle x,u\rangle|$ attains its maximum.
On the set $\frac34x_0+\frac14 K$, which has relative
volume $4^{-n}$, the absolute value of this linear
functional is at least half its maximum.

Consequently, for $q\ge n$,
\[
 \frac{Z_q}{\sqrt q}
 \subseteq C\frac{Z_n}{\sqrt n}.
\]
By monotonicity of moments, it therefore suffices to
consider the dyadic values $q_j=2^j\le n$, together
with $n$. Setting $A_j=Z_{q_j}/\sqrt{q_j}$, we have
\[
 \Psi_2(K)\subseteq C\operatorname{conv}\bigcup_j A_j.
\]

We now use the duality of covering numbers
\cite{AMS}. Since
\[
 \left(\operatorname{conv}\bigcup_j A_j\right)^\circ
 =\bigcap_j A_j^\circ,
\]
and
\[
 N\left(\B,2t\bigcap_j A_j^\circ\right)
 \le\prod_j N(\B,tA_j^\circ),
\]
duality gives
\[
 \log N(\Psi_2(K),Ct\B)
 \le C\sum_j\log N(A_j,t\B).
\]
The product bound follows by intersecting the covers
of $\B$ by translates of $tA_j^\circ$. Each nonempty
intersection is contained in a translate of
$2t\bigcap_j A_j^\circ$.

We may now apply the covering estimates
\eqref{eq:centroid-covering} established above for the
normalized centroid bodies. For $t\ge C_0$, we obtain
\begin{align*}
 \log N(\Psi_2(K),Ct\B)
 &\le \frac C{t^2}
       \sum_j q_j\log\left(\e+\frac{nt^2}{q_j}\right)\\
 &\le \frac C{t^2}
       \sum_j q_j
       \left(\log(\e+t^2)+\log\frac n{q_j}\right)\\
 &\le C\frac n{t^2}\log(\e+t),
\end{align*}
where the last inequality follows from
\[
 \sum_j q_j\le Cn,\qquad
 \sum_j q_j\log\frac n{q_j}\le Cn.
\]

In particular, $\Psi_2(K)$ admits a cover by
$\e^{Cn}$ Euclidean balls of constant radius.
Refining this cover by the standard volumetric
estimate gives the asserted bound at small scales.

Furthermore, by Borell's inequality,
\[
 A_j\subseteq C\sqrt{q_j}\B\subseteq C\sqrt n\B,
\]
and hence $\Psi_2(K)\subseteq C\sqrt n\B$.

Finally, if $K$ is an isotropic crosspolytope, then
$K\simeq nB_1^n$. The initial observation gives
\[
 \Psi_2(K)\supseteq \frac{Z_n}{\sqrt n}
 \supseteq c\sqrt n B_1^n.
\]
Sch\"utt's covering estimates \cite{Schuett} show
that the coarse-scale bound is optimal. The optimality
at small scales follows from the inclusion
$\Psi_2(K)\supseteq Z_2/\sqrt2=\B/\sqrt2$.
\end{proof}

\section{A sharp low-\texorpdfstring{$M^*$}{M*} theorem
for log-concave rows}\label{sec:low}

We now apply our Gaussian comparison theorem to the
study of random sections of convex bodies.

Let $\Gamma:\R^n\to\R^N$ be the random linear map
\[
 \Gamma x=(\langle X_i,x\rangle)_{i=1}^N,
\]
where $X_1,\ldots,X_N$ are independent isotropic
log-concave random vectors, not necessarily
identically distributed.

\begin{theorem}\label{thm:low}
Let $K$ be an origin-symmetric convex body in $\R^n$
and let $1\le N<n$. Then with probability at least $1-2\e^{-cN}$,
\begin{equation}\label{eq:low}
 \diam(K\cap\ker\Gamma)
 \le Cw(K)\min\left\{
 1,\frac1{\sqrt N}
   +\frac{\sqrt{\log(\e n)}}N
 \right\}.
\end{equation}

The order is optimal uniformly in $n,N$ when only $w(K)$
is specified.
\end{theorem}

\begin{proof}
Our aim is to find $r>0$ such that, with high
probability,
\[
 K\cap rS^{n-1}\cap\ker\Gamma=\emptyset.
\]
Indeed, since $K$ is convex and contains the origin,
this implies that $K\cap\ker\Gamma\subseteq r\B$.

We use the small-ball method of Mendelson
\cite{Mendelson}. By isotropy and the moment
comparison for log-concave random variables,
\[
 \E|\langle X_i,u\rangle|^2=1,\qquad
 \E|\langle X_i,u\rangle|^4\le C
\]
for every $u\in S^{n-1}$ and every $1\le i\le N$.
Hence the Paley--Zygmund inequality gives
numerical constants $c_0,p_0>0$ such that
\[
 \Pp(|\langle X_i,u\rangle|\ge c_0)\ge p_0.
\]

Let $\phi:\R\to[0,1]$ be the Lipschitz function
\[
 \phi(s)=\min\left\{1,
 \left(\frac{2|s|}{c_0}-1\right)_+\right\}.
\]
In particular, $\phi(0)=0$ and
\[
 \E\phi(\langle X_i,u\rangle)\ge p_0
 \qquad(u\in S^{n-1}).
\]

Set
\[
 T=\frac1rK\cap S^{n-1}.
\]
We may assume that $T$ is nonempty, since otherwise
there is nothing to prove. Consider
\[
 D_T=\sup_{u\in T}\left|
 \frac1N\sum_{i=1}^N
 \left(\phi(\langle X_i,u\rangle)
       -\E\phi(\langle X_i,u\rangle)\right)
 \right|.
\]
For every $u\in T$, we have
\[
 \frac1N\sum_{i=1}^N\phi(\langle X_i,u\rangle)
 \ge p_0-D_T.
\]
Consequently, if $D_T<p_0/2$, then no vector of $T$
belongs to $\ker\Gamma$.

It therefore suffices to estimate $D_T$.
By symmetrization and the contraction principle,
\begin{align*}
 \E D_T
 &\le\frac CN
 \E\sup_{u\in T}
 \left|\sum_{i=1}^N
 \varepsilon_i\langle X_i,u\rangle\right|\\
 &=\frac C{\sqrt N}
 \E\sup_{u\in T}
 \left|\left\langle
 \frac1{\sqrt N}\sum_{i=1}^N\varepsilon_iX_i,u
 \right\rangle\right|,
\end{align*}
where the $\varepsilon_i$ are independent
Rademacher variables, independent of the $X_i$.

Since $T\subseteq r^{-1}K$ and $K=-K$, it follows that
\begin{equation}\label{eq:low-complexity}
 \E D_T
 \le\frac C{r\sqrt N}
 \E h_K\left(
 \frac1{\sqrt N}\sum_{i=1}^N\varepsilon_iX_i
 \right).
\end{equation}

This is precisely where our Gaussian comparison
theorem enters. For every fixed choice of the signs,
the vectors $\varepsilon_iX_i$ are independent,
isotropic and log-concave. Apply the upper estimate
\eqref{eq:double} of Corollary~\ref{thm:main} to $h_K$. This gives
\[
 \E h_K\left(
 \frac1{\sqrt N}\sum_{i=1}^N\varepsilon_iX_i
 \right)
 \le C\sqrt{1+\frac{\log(\e n)}N}\,w(K).
\]

Inserting this estimate in \eqref{eq:low-complexity},
we obtain
\[
 \E D_T
 \le\frac{Cw(K)}r
 \left(\frac1{\sqrt N}
       +\frac{\sqrt{\log(\e n)}}N\right).
\]
Hence, choosing
\[
 r=C_1w(K)\left(\frac1{\sqrt N}
       +\frac{\sqrt{\log(\e n)}}N\right),
\]
with $C_1$ sufficiently large, we have
$\E D_T\le p_0/4$.

Since $0\le\phi\le1$, changing any one of the vectors
$X_i$ changes $D_T$ by at most $1/N$.
The bounded-differences inequality therefore gives
\[
 \Pp(D_T\ge p_0/2)
 \le\Pp(D_T-\E D_T\ge p_0/4)
 \le\e^{-cN}.
\]
Thus, with the required probability,
\[
 K\cap rS^{n-1}\cap\ker\Gamma=\emptyset,
\]
and consequently
\[
 \diam(K\cap\ker\Gamma)\le2r.
\]

Finally, since $K$ is symmetric, comparison with a
diameter segment gives
\[
 \diam(K)\le Cw(K).
\]
Combining this deterministic estimate with the
preceding bound proves \eqref{eq:low}.
\end{proof}

\begin{remark}
If $K\subseteq T\B$, Remark~\ref{rem:quadratic} permits
$C\log(\e+\tr(TT^{\mathsf T})/w(K)^2)$ in place of
$\log(\e n)$. For ellipsoids, or bodies contained in an
ellipsoid of comparable Gaussian width, this gives
$\diam(K\cap\ker\Gamma)\le Cw(K)/\sqrt N$.
\end{remark}

\subsection*{Optimality}

We show that neither term in the dimension-dependent bound can be
removed from a uniform estimate through the Gaussian
width.

\medskip
\noindent\emph{The term $N^{-1/2}$.}
Let $E\subseteq\R^n$ be an $(N+1)$-dimensional
subspace and take
\[
 K=(\B\cap E)+\sqrt{\frac{N+1}{n}}\,\B.
\]
Then
\[
 w(K)\le2\sqrt{N+1}.
\]
Since every subspace of codimension at most $N$
intersects $E$ nontrivially, we have
\[
 \diam(K\cap\ker\Gamma)\ge2.
\]
Consequently,
\[
 \frac{\diam(K\cap\ker\Gamma)}{w(K)}
 \ge\frac c{\sqrt N}.
\]
Notice that this estimate holds deterministically,
independently of the distribution of the rows.

\medskip
\noindent\emph{The term $\sqrt{\log(\e n)}/N$.}
Assume that $N\le c_1\log n$, where $c_1>0$
is a sufficiently small numerical constant.
Let the entries of $\Gamma$ be independent symmetric
exponential random variables of variance one.
Write $a_1,\ldots,a_n$ for the columns of $\Gamma$.

We first show that, with probability at least $1-\e^{-cN}$,
\begin{equation}\label{eq:exponential-hull}
 c\log n\,B_1^N
 \subseteq\conv\{\pm a_2,\ldots,\pm a_n\}.
\end{equation}
To see this, set
\[
 t=\frac{\log n}{2\sqrt2}.
\]
For each $1\le i\le N$ and each $j\ge2$,
\[
 \Pp(|(a_j)_i|\ge t)=n^{-1/2}.
\]
Moreover, if $c_1$ is sufficiently small,
\[
 \E\sum_{k\ne i}|(a_j)_k|
 \le N\le\frac t4.
\]
By Markov's inequality and independence of the
entries of $a_j$, it follows that
\begin{equation}\label{eq:good-column}
 \Pp\left(
 |(a_j)_i|\ge t,\quad
 \sum_{k\ne i}|(a_j)_k|\le\frac t2
 \right)\ge\frac1{2\sqrt n}.
\end{equation}

By independence over $j$ and a union bound over $i$, except
on an event of probability at most $N\e^{-c\sqrt n}$ each
$i$ admits such a column. For $z\in\R^N$, take $i$ with
$|z_i|=\|z\|_\infty$. The corresponding column gives
\[
 \max_{j\ge2}|\langle a_j,z\rangle|\ge(t/2)\|z\|_\infty,
\]
which proves \eqref{eq:exponential-hull}. Also
$\E\exp(\|a_1\|_1/\sqrt2)=2^N$, so
$\Pp(\|a_1\|_1>CN)\le 2^N\e^{-CN/\sqrt2}\le\e^{-cN}$. Thus with probability at least $1-2\e^{-cN}$,
there exists a vector
$y\in\R^n$ satisfying
\[
 y_1=0,\qquad
 \Gamma y=-a_1,\qquad
 \|y\|_1\le\frac{CN}{\log n}.
\]

Consider the symmetric convex body
\[
 K=\left\{x\in\R^n:
 |x_1|+\frac{\log n}{CN}
 \sum_{j=2}^n|x_j|\le1\right\},
\]
where $C$ is chosen sufficiently large.
Then
\[
 \frac12(e_1+y)\in K\cap\ker\Gamma.
\]
Since the first coordinate of this vector is $1/2$,
we obtain
\[
 \diam(K\cap\ker\Gamma)\ge1.
\]

On the other hand,
\begin{align*}
 w(K)
 &=\E\max\left\{
 |G_1|,\frac{CN}{\log n}
 \max_{2\le j\le n}|G_j|
 \right\}\\
 &\le C\left(1+\frac{N}{\sqrt{\log n}}\right).
\end{align*}
Therefore, with probability at least $1-2\e^{-cN}$,
\[
 \frac{\diam(K\cap\ker\Gamma)}{w(K)}
 \ge c\min\left\{1,\frac{\sqrt{\log n}}N\right\}.
\]

Finally, if $N>c_1\log n$, then
\[
 \frac{\sqrt{\log(\e n)}}N
 \lesssim\frac1{\sqrt N},
\]
and the Euclidean example already gives the
required lower bound. Combining the two examples
proves the optimality of the dimension-dependent bound in the
whole range $1\le N<n$.
\section{Gaussian approximation of matrix means}
\label{sec:matrix}

Gaussian approximation of sums of random matrices
has been extensively studied; see, in particular,
the spectral comparison results of Brailovskaya
and van Handel \cite{BvH}.
Here our aim is to use the matrix form of
Theorem~\ref{thm:two-sided} to control simultaneously
matrix norms, singular values and all deterministic
left and right compressions.

For a random matrix $Y$, we write $\Cov(Y)$ for
the covariance matrix of its vectorization.

\begin{corollary}[Gaussian approximation of matrix means]
\label{cor:matrixmean}
Let $Y_1,\ldots,Y_m$ be independent centered
log-concave $d_1\times d_2$ random matrices and put
\[
 S_m=\frac1{\sqrt m}\sum_iY_i,
 \qquad
 \Sigma=\frac1m\sum_i\Cov(Y_i).
\]
Assume that $d=\rank\Sigma\ge1$ and
$\Cov(Y_i)\preceq\Lambda\Sigma$ for every $i$.
Let $G_\Sigma$ be a centered Gaussian matrix
with covariance $\Sigma$.

Then, for every matrix norm,
\begin{equation}\label{eq:matrix-mean}
 \frac{c_\Lambda\E\|G_\Sigma\|}
      {\sqrt{1+\log(\e d)/m}}
 \le\E\|S_m\|
 \le C_\Lambda\sqrt{1+\frac{\log(\e d)}m}
                  \,\E\|G_\Sigma\|.
\end{equation}
Moreover, if $0<\varepsilon<1$ and
$m\ge C_\Lambda\varepsilon^{-2}\log(\e d)$, then
\[
 (1-\varepsilon)\E\|G_\Sigma\|
 \le\E\|S_m\|
 \le(1+\varepsilon)\E\|G_\Sigma\|.
\]

There is a single coupling of $S_m$ and $G_\Sigma$
such that, simultaneously for all deterministic
matrices $A,B$ of compatible sizes,
\begin{equation}\label{eq:compressions}
 \E\|A(S_m-G_\Sigma)B\|_{\HS}^2
 \le\frac{C_\Lambda}{m}\E\|AG_\Sigma B\|_{\HS}^2.
\end{equation}
In particular, writing $s_j$ for singular values
in decreasing order, the same coupling satisfies
\begin{equation}\label{eq:matrix-values}
 \E\sum_j|s_j(S_m)-s_j(G_\Sigma)|^2
 \le\frac{C_\Lambda}{m}\tr\Sigma.
\end{equation}
\end{corollary}

\begin{proof}
The first two assertions follow directly from
\eqref{eq:norm-factor} and \eqref{eq:relative-norm},
applied on the range of $\Sigma$.

For the remaining assertions, take $\delta=0$
in Theorem~\ref{thm:two-sided}. The two convex
orders imply that $Z_{m,0}$ has the law of
$G_\Sigma$. Moreover, \eqref{eq:all-linear}
applied to the linear map $Y\mapsto AYB$ gives
\eqref{eq:compressions}.

Taking $A$ and $B$ to be identity matrices gives
\[
 \E\|S_m-G_\Sigma\|_{\HS}^2
 \le\frac{C_\Lambda}{m}\tr\Sigma.
\]
Finally, Mirsky's inequality \cite{Mirsky},
\[
 \sum_j|s_j(A)-s_j(B)|^2\le\|A-B\|_{\HS}^2,
\]
gives \eqref{eq:matrix-values}.
\end{proof}

\begin{remark}[Effective ranks]
For the operator norm, the logarithmic factor in
Corollary~\ref{cor:matrixmean} can be refined.
Recall that the effective rank of a nonzero
positive semidefinite matrix $M$ is
\[
 r_{\rm eff}(M)=\frac{\tr M}{\|M\|_{\op}}.
\]
Since
\[
 \big|\|A\|_{\op}-\|B\|_{\op}\big|
 \le\|A-B\|_{\HS},
\]
the observation following \eqref{eq:norm-factor}
allows us to replace $\log(\e d)$ by
\[
 C\log\left(\e+
      \frac{\tr\Sigma}{(\E\|G_\Sigma\|_{\op})^2}\right).
\]
On the other hand, for any unit vector $u$,
the Gaussian moment comparison gives
\[
 (\E\|G_\Sigma\|_{\op})^2
 \ge(\E|G_\Sigma u|)^2
 \ge c\E|G_\Sigma u|^2.
\]
Taking the supremum over $u$, and applying the
same argument to the transpose, yields
\[
 (\E\|G_\Sigma\|_{\op})^2
 \ge c\max\left\{
  \|\E G_\Sigma G_\Sigma^{\mathsf T}\|_{\op},
  \|\E G_\Sigma^{\mathsf T}G_\Sigma\|_{\op}
 \right\}.
\]
Since both covariance matrices on the right have
trace $\tr\Sigma$, the logarithmic factor can
therefore be bounded by
\[
 C\log\left(\e+\min\left\{
 r_{\rm eff}(\E G_\Sigma G_\Sigma^{\mathsf T}),
 r_{\rm eff}(\E G_\Sigma^{\mathsf T}G_\Sigma)
 \right\}\right).
\]
\end{remark}

\begin{remark}[Optimality]
The factors in \eqref{eq:matrix-mean} are optimal
as uniform estimates in terms of $d$ and $m$.
Indeed, for diagonal matrices with independent
symmetric exponential entries of variance one,
Jensen's inequality gives
\[
 \E\|S_m\|_{\op}
 \ge\frac1{\sqrt m}\E\|Y_1\|_{\op}
 \gtrsim\frac{\log(\e d)}{\sqrt m}.
\]
For diagonal matrices with independent entries
uniformly distributed on $[-\sqrt3,\sqrt3]$,
we have instead
\[
 \E\|S_m\|_{\op}\le\sqrt{3m}.
\]
In both cases,
\[
 \E\|G_\Sigma\|_{\op}\simeq\sqrt{\log(\e d)}.
\]
These examples give the required orders when
$m\le\log(\e d)$, while the remaining range
is covered by Gaussian examples.
\end{remark}

\section{Concentration on a convex set of large measure}
\label{sec:convex-concentration}

Let $X_1,\ldots,X_m$ be independent isotropic log-concave
random vectors in $\R^n$. Throughout this section we write
\[
 Y=S_m=\frac1{\sqrt m}\sum_{j=1}^m X_j,\qquad
 \mu=\mathcal L(Y),\qquad
 \mu_\Omega=\mu(\,\cdot\mid\Omega).
\]
We write $C_{\rm LS}(\nu)$ for the least constant $C$
such that
\[
 \operatorname{Ent}_\nu(g^2)
 \le 2C\int|\nabla g|^2\,d\nu
\]
for every smooth compactly supported function $g$.

Our aim is to find a convex set of large measure on
which the logarithmic Sobolev constant of $S_m$ improves
with the number of summands.

\begin{theorem}\label{thm:convex-restriction}
For every $0<\varepsilon<1/2$ there exists a symmetric
convex body $\Omega\subset\R^n$ such that
\[
 \mu(\Omega)\ge1-\varepsilon,\qquad
 C_{\rm LS}(\mu_\Omega)
 \le C\left(1+\frac{\log(\e n/\varepsilon)}m\right).
\]
The order of the bound is optimal.
\end{theorem}

\begin{proof}
Put
\[
 v=C_0\left(1+\frac{\log(\e n/\varepsilon)}m\right).
\]
By the upper coupling \eqref{eq:upperorder}, which
follows from Theorem~\ref{thm:two-sided}, we may couple
$Y$ with a random vector $Z$ such that
\[
 Z\preceq_{\rm cx}\sqrt vG,\qquad
 \E|Y-Z|^2\le C\frac nm\e^{-cmv}
 \le\frac\varepsilon8,
\]
provided $C_0$ is sufficiently large.

Let $A=\{|Y-Z|\le1\}$ and, for $\theta\in S^{n-1}$,
put
\[
 g_\theta(x)=
 \exp\left(\frac{\langle x,\theta\rangle^2}{16v}\right).
\]
Then $\Pp(A^c)\le\varepsilon/8$. Moreover, on $A$,
\[
 \langle Y,\theta\rangle^2
 \le 2\langle Z,\theta\rangle^2+2.
\]
Consequently, by convex order,
\begin{align*}
 \E[\mathbf1_Ag_\theta(Y)]
 &\le \e^{1/(8v)}
       \E\e^{\langle Z,\theta\rangle^2/(8v)}\\
 &\le \e^{1/(8v)}\E\e^{g^2/8}
 \le\frac32,
\end{align*}
where $g$ is a standard Gaussian random variable.

Thus our comparison theorem provides a common event
of large probability on which all linear functionals
have subgaussian moments. We now replace this event
by a convex restriction of $\mu$.

Let $\Theta$ be a finite $1/2$-net of $S^{n-1}$ and
put $w(x)=\Pp(A\mid Y=x)$. We have
\[
 \int w\,d\mu=\Pp(A),\qquad
 \int wg_\theta\,d\mu\le2\Pp(A),
 \quad \theta\in\Theta.
\]
Applying the convex reweighting lemma of Song and Zhang
\cite[Lemma~3.4]{SZmodified}, we obtain a nonnegative
linear combination $\Phi$ of the functions $g_\theta$,
$\theta\in\Theta$, such that
\[
 \int\e^{-\Phi}\,d\mu\ge\Pp(A)^2,\qquad
 \int g_\theta\e^{-\Phi}\,d\mu\le4
 \quad(\theta\in\Theta).
\]
In particular, $\Phi$ is even and convex.

Choose a Euclidean ball $B$ centered at the origin
with $\mu(B^c)\le\varepsilon/2$ and set
\[
 \Omega=B\cap\{\Phi\le1\}.
\]
Since
\begin{align*}
 (1-\e^{-1})\mu(\Phi>1)
 &\le\int(1-\e^{-\Phi})\,d\mu\\
 &\le1-\Pp(A)^2
 \le\varepsilon/4,
\end{align*}
we obtain $\mu(\Omega)\ge1-\varepsilon$.
Moreover, for every $\theta\in\Theta$,
\[
 \int_\Omega g_\theta\,d\mu
 \le \e\int g_\theta\e^{-\Phi}\,d\mu
 \le4\e.
\]
It follows that
\[
 \|\langle\cdot,\theta\rangle\|_{\psi_2(\mu_\Omega)}
 \le C\sqrt v,\qquad \theta\in\Theta.
\]

By the triangle inequality for the $\psi_2$ norm and
the definition of $\Theta$,
\[
 \sup_{\theta\in S^{n-1}}
 \|\langle\cdot,\theta\rangle\|_{\psi_2(\mu_\Omega)}
 \le
 2\max_{\theta\in\Theta}
 \|\langle\cdot,\theta\rangle\|_{\psi_2(\mu_\Omega)}
 \le C\sqrt v.
\]
Centering the linear functionals changes this bound
by at most a numerical factor. Since $\mu_\Omega$ is
log-concave, the log-Sobolev theorem for subgaussian
log-concave measures \cite[Theorem~1.1]{OAIlogsob}
gives
\[
 C_{\rm LS}(\mu_\Omega)\le Cv.
\]
This proves the upper bound.
\end{proof}
\begin{proof}[Optimality]
Let the coordinates of the $X_i$ be independent symmetric
exponential random variables of variance one. Consider
any measurable set $\Omega$ with $\mu(\Omega)\ge1-\varepsilon$
and write $L=C_{\rm LS}(\mu_\Omega)$.

First, $L\ge c$. Indeed, the one-dimensional marginals
of $\mu$ have numerically bounded densities, and conditioning
on a set of probability at least $1/2$ preserves this
property. Hence their conditional variances are bounded
below by a numerical constant. The assertion follows
since the log-Sobolev inequality implies the Poincar\'e
inequality.

Put
\[
 p=\log(\e n/\varepsilon),\qquad
 t=\frac{p}{4\sqrt{2m}}.
\]
By independence and symmetry of the summands,
\[
 \Pp(Y_j\ge t)
 \ge\frac14\e^{-\sqrt{2m}t}
 =\frac14\e^{-p/4}.
\]
Since the coordinates of $Y$ are independent,
\[
 \Pp\left(\max_{1\le j\le n}Y_j\ge t\right)
 \ge1-\exp\left(-\frac n4\e^{-p/4}\right).
\]
For $p$ larger than a numerical constant, subtracting
the probability of $\Omega^c$ gives
\[
 \mu_\Omega\left(\max_{1\le j\le n}x_j\ge t\right)
 \ge c\varepsilon.
\]

On the other hand, $|\int x_j\,d\mu_\Omega|\le\sqrt2$.
Thus, if $t\ge2\sqrt2$, Herbst's argument and the union
bound give
\[
 \mu_\Omega\left(\max_{1\le j\le n}x_j\ge t\right)
 \le n\e^{-ct^2/L}.
\]
Combining the last two estimates, we obtain
\[
 L\ge\frac{ct^2}{\log(Cn/\varepsilon)}
 \ge c\frac pm.
\]
Together with $L\ge c$, this yields
\[
 L\ge c\left(1+\frac{\log(\e n/\varepsilon)}m\right).
\]
The remaining range, in which $p$ or $t$ is bounded
by a numerical constant, follows from $L\ge c$.
\end{proof}
\subsection{Concentration of Lipschitz functions}

\begin{corollary}\label{cor:sum-concentration}
For every $0<\varepsilon<1/2$, the set $\Omega$
of Theorem~\ref{thm:convex-restriction} satisfies
\begin{equation}\label{eq:common-concentration}
 \Pp\big(Y\in\Omega,\ |f(Y)-\E f(Y)|>t\big)
 \le2\exp\left(
 -\frac{ct^2}{1+m^{-1}\log(\e n/\varepsilon)}
 \right)
\end{equation}
for every $1$-Lipschitz function $f$ and every $t>0$.
In particular, if $m\ge\log(\e n)$, there is a
symmetric convex body $\Omega$ of measure at least
$1-\e^{-m}$ such that
\[
 \Pp\big(Y\in\Omega,\ |f(Y)-\E f(Y)|>t\big)
 \le2\e^{-ct^2}
\]
for every $1$-Lipschitz function $f$.
\end{corollary}

\begin{proof}
Theorem~\ref{thm:convex-restriction} and Herbst's
argument give
\[
 \mu_\Omega\left(
 \left|f-\int f\,d\mu_\Omega\right|>t
 \right)
 \le2\exp\left(
 -\frac{ct^2}{1+m^{-1}\log(\e n/\varepsilon)}
 \right).
\]
It remains to replace the conditional mean by the
original one. By Cauchy--Schwarz,
\[
 \left|\int f\,d\mu_\Omega-\E f(Y)\right|
 \le\sqrt{\frac{\varepsilon}{1-\varepsilon}
                    \Var f(Y)}
 \le C\sqrt\varepsilon,
\]
where the last inequality follows from KLS.
This proves \eqref{eq:common-concentration},
after adjusting the numerical constant.

For the last assertion take $\varepsilon=\e^{-m}$.
\end{proof}

We will also use the following classical consequence of
the Poincar\'e inequality:
\begin{equation}\label{eq:global-concentration}
 \Pp\big(|f(Y)-\E f(Y)|>t\big)
 \le2\exp\big(-c\min\{t^2,t\sqrt m\}\big).
\end{equation}
For completeness, this follows directly from the
exponential integrability under the Poincar\'e inequality
of Bobkov and Ledoux \cite{BobkovLedoux}.
Indeed, consider the martingale
\[
 M_j=\E[f(Y)\mid X_1,\ldots,X_j],
 \qquad 0\le j\le m.
\]
With $X_1,\ldots,X_{j-1}$ fixed, $M_j$ is
$m^{-1/2}$-Lipschitz as a function of $X_j$.
Thus the conditional exponential moment estimate gives
\[
 \E[\e^{\lambda(M_j-M_{j-1})}
      \mid X_1,\ldots,X_{j-1}]
 \le\e^{C\lambda^2/m},
 \qquad |\lambda|\le c\sqrt m.
\]
Successive conditioning yields
\[
 \E\e^{\lambda(f(Y)-\E f(Y))}
 \le\e^{C\lambda^2},
 \qquad |\lambda|\le c\sqrt m.
\]
Optimizing over $\lambda$ proves
\eqref{eq:global-concentration}.
\subsection{Uniform approximation of second moments}

We now apply the preceding estimates to the empirical
second moments of a finite family of Lipschitz functions.
The important point is that the exceptional set in
\eqref{eq:common-concentration} is independent of the
choice of the function.

\begin{corollary}\label{cor:empirical-lipschitz}
Let $Y_1,\ldots,Y_N$ be independent copies of $Y$
and let $\mathcal F$ be a nonempty finite family
of functions $f:\R^n\to\R$ satisfying
\[
 \Lip(f)\le1,\qquad \E f(Y)^2=1.
\]
For $q=\log(2|\mathcal F|)$, we have
\begin{equation}\label{eq:empirical-lipschitz}
 \E\sup_{f\in\mathcal F}
 \left|\frac1N\sum_{i=1}^N f(Y_i)^2-1\right|
 \le C\left(
 \sqrt{\frac qN}+\frac qN
 \left(1+\frac{\min\{q,\log(\e n)\}}m\right)
 \right).
\end{equation}
In particular, if $m\ge\min\{q,\log(\e n)\}$,
the right-hand side is bounded by
$C(\sqrt{q/N}+q/N)$.
\end{corollary}

\begin{proof}
Put
\[
 v=1+\frac{\min\{q,\log(\e n)\}}m.
\]
We first show that there is a common event $A$ such that
\begin{equation}\label{eq:empirical-good}
 \sup_{f\in\mathcal F}
 \E[\mathbf1_A\e^{cf(Y)^2/v}]\le C
\end{equation}
and
\begin{equation}\label{eq:empirical-bad}
 \E\left[\mathbf1_{A^c}
          \sup_{f\in\mathcal F}|f(Y)|^4\right]\le C.
\end{equation}

Suppose first that $q\ge\log(\e n)$.
Take $\varepsilon=(2n)^{-4}$ in
Theorem~\ref{thm:convex-restriction}
and put $A=\{Y\in\Omega\}$.
Since $|\E f(Y)|\le1$, integration of
\eqref{eq:common-concentration} gives
\eqref{eq:empirical-good}.

To prove \eqref{eq:empirical-bad}, observe that,
for every $f\in\mathcal F$,
\[
 |f(0)|\le\E|f(Y)|+\E|Y|\le1+\sqrt n.
\]
Hence
\[
 \sup_{f\in\mathcal F}|f(Y)|\le1+\sqrt n+|Y|.
\]
Since $\E|Y|^8\le Cn^4$, Cauchy--Schwarz gives
\begin{align*}
 \E\left[\mathbf1_{A^c}
          \sup_{f\in\mathcal F}|f(Y)|^4\right]
 &\le\sqrt\varepsilon
       \big(\E(1+\sqrt n+|Y|)^8\big)^{1/2}\\
 &\le Cn^2\sqrt\varepsilon\le C.
\end{align*}

Suppose now that $q<\log(\e n)$. In this case it is
enough to use the global concentration estimate
\eqref{eq:global-concentration}. Put
\[
 R=C_0\left(\sqrt q+\frac q{\sqrt m}\right),
 \qquad A=\left\{
 \sup_{f\in\mathcal F}|f(Y)|\le R\right\},
\]
where $C_0$ is sufficiently large.
For $2\le t\le R$, we have
\[
 \frac{t^2}{v}\le C\min\{t^2,t\sqrt m\}.
\]
Consequently, \eqref{eq:global-concentration} gives
\[
 \Pp(A,\ |f(Y)|>t)\le2\e^{-ct^2/v},
\]
after changing $c$ to include the remaining values of
$t$. Integration gives \eqref{eq:empirical-good}.

Moreover, by the union bound, for $t\ge R$,
\begin{align*}
 \Pp\left(\sup_{f\in\mathcal F}|f(Y)|>t\right)
 &\le2|\mathcal F|
       \exp\big(-c\min\{t^2,t\sqrt m\}\big)\\
 &\le\exp\big(-c'\min\{t^2,t\sqrt m\}\big).
\end{align*}
The second inequality follows from the choice of $R$.
Integrating this bound proves \eqref{eq:empirical-bad}.

We have thus proved \eqref{eq:empirical-good}
and \eqref{eq:empirical-bad} in both cases.

\smallskip
\noindent\emph{The empirical estimate.}
Let $\eta_1,\ldots,\eta_N$ be independent Rademacher
variables, independent of the sample. By symmetrization,
\[
 \E\sup_{f\in\mathcal F}
 \left|\frac1N\sum_{i=1}^Nf(Y_i)^2-1\right|
 \le\frac2N\E\sup_{f\in\mathcal F}
 \left|\sum_{i=1}^N\eta_i f(Y_i)^2\right|.
\]
We split the sum according to whether the corresponding
sample belongs to $A$ or $A^c$.

By KLS and the normalization of the functions,
$\E|f(Y)|^8\le C$ uniformly over $f\in\mathcal F$.
Together with \eqref{eq:empirical-good}, this gives
\[
 \E[\mathbf1_Af(Y)^4\e^{cf(Y)^2/(2v)}]
 \le
 (\E|f(Y)|^8)^{1/2}
 \big(\E[\mathbf1_A\e^{cf(Y)^2/v}]\big)^{1/2}
 \le C.
\]
Using $\cosh s\le1+s^2\e^{|s|}$, we thus obtain
\[
 \E\exp\big(\lambda\eta f(Y)^2\mathbf1_A\big)
 \le\e^{C\lambda^2},
 \qquad |\lambda|\le c/v.
\]
By independence and the exponential maximal inequality,
\begin{align*}
 \E\sup_{f\in\mathcal F}
 \left|\sum_{i=1}^N
 \eta_i f(Y_i)^2\mathbf1_{A}(Y_i)\right|
 &\le\inf_{0<\lambda\le c/v}
       \left(\frac q\lambda+CN\lambda\right)\\
 &\le C(\sqrt{Nq}+vq).
\end{align*}

For the contribution of the complement, condition on
the sample and use the maximal inequality for
Rademacher sums. By \eqref{eq:empirical-bad},
\begin{align*}
 &\E\sup_{f\in\mathcal F}
 \left|\sum_{i=1}^N
 \eta_i f(Y_i)^2\mathbf1_{A^c}(Y_i)\right|\\
 &\qquad\le
 \sqrt{2q}\left(
 \sum_{i=1}^N
 \E\left[\mathbf1_{A^c}(Y_i)
          \sup_{f\in\mathcal F}|f(Y_i)|^4\right]
 \right)^{1/2}\\
 &\qquad\le C\sqrt{Nq}.
\end{align*}
Combining the two estimates and dividing by $N$
proves \eqref{eq:empirical-lipschitz}.
\end{proof}

\begin{remark}
The logarithmic factor in
\eqref{eq:empirical-lipschitz} cannot in general
be removed. Indeed, take $m=N=1$, let $X$ have
independent symmetric exponential coordinates
of variance one, and take
$\mathcal F=\{x\mapsto x_j:1\le j\le n\}$.
Then
\[
 \E\max_{j\le n}|X_j^2-1|
 \asymp\log^2(\e n).
\]
In contrast, once $m\ge\log(\e n)$,
Corollary~\ref{cor:empirical-lipschitz} gives the
Gaussian rate for every finite family of
normalized Lipschitz functions.
\end{remark}
\begin{remark}[Empirical covariance of Lipschitz images]
\label{rem:empirical}
We record a further consequence of the spectral gap.
Let $Z_1,\ldots,Z_N$ be independent isotropic vectors
in $\R^n$ with Poincar\'e constants at most $T$.
Then, for $N\ge n$, with probability at least
$1-2\e^{-c\sqrt n}$,
\[
 \left\|\frac1N\sum_{i=1}^N Z_i\otimes Z_i-I
 \right\|_{\op}
 \le CT\sqrt{\frac nN}.
\]
This follows from the covariance estimation theorem
of Adamczak, Litvak, Pajor and Tomczak-Jaegermann
\cite[Theorem~1 and Example~3]{ALPT}.

In particular, the same order holds when
$Z_i=\Phi_i(X_i)$ are isotropic Lipschitz images
of independent isotropic log-concave vectors,
provided the Lipschitz constants of the maps
$\Phi_i$ are uniformly bounded. Indeed, the
Poincar\'e inequality and the chain rule give
\begin{align*}
 \Var(f(Z_i))
 &=\Var(f\circ\Phi_i(X_i))\\
 &\le C_P(X_i)\E|\nabla(f\circ\Phi_i)(X_i)|^2\\
 &\le C_P(X_i)\Lip(\Phi_i)^2
                     \E|\nabla f(Z_i)|^2.
\end{align*}
By KLS, the Poincar\'e constants of the $Z_i$
are therefore bounded by a numerical constant.
Consequently,
\[
 \left\|\frac1N\sum_{i=1}^NZ_i\otimes Z_i-I
 \right\|_{\op}
 \le C\sqrt{\frac nN}.
\]
This conclusion requires no log-concavity
assumption on the laws of the images themselves.
\end{remark}

\noindent\textbf{AI Statement.} The author was interested in finding a proof of the Eldan-Lehec and Paouris-Pathak theorem without stochastic localisation. He proved the gaussian comparison (i.e. the main Theorem) with $\E F(X)$ and $\E G(X)$ without any AI use. He then prompted ChatGPT to prove the theorem with $\E F(S_m)$ analogously. ChatGPT provided a proof using heavy stochastic localisation. However, the author realized from this proof that he was missing the  (fantastic!) idea of the construction of $\Pi_t$'s. The connection with all the applications belongs entirely to the author.\\
After all results were obtained, ChatGPT was used heavily to polish the LaTeX and the English. 
\bibliographystyle{amsplain}
\bibliography{gaussian_comparison}
\end{document}